\documentclass[11pt,a4paper]{article}
\usepackage[T1]{fontenc}
\usepackage{lmodern}
\usepackage{amsmath,amssymb,amsthm,mathtools}
\usepackage[a4paper,margin=27mm]{geometry}
\usepackage{microtype}
\usepackage{booktabs}
\usepackage[hidelinks]{hyperref}
\numberwithin{equation}{section}
\newtheorem{theorem}{Theorem}[section]
\newtheorem{lemma}[theorem]{Lemma}
\newtheorem{proposition}[theorem]{Proposition}
\newtheorem{corollary}[theorem]{Corollary}
\theoremstyle{definition}
\newtheorem{definition}[theorem]{Definition}
\theoremstyle{remark}
\newtheorem{remark}[theorem]{Remark}
\newcommand{\R}{\mathbb R}
\newcommand{\RM}{\mathcal R_M}
\newcommand{\LH}{\mathcal L_H}
\newcommand{\AH}{\mathcal A_H}
\newcommand{\norm}[1]{\left\lVert #1\right\rVert}
\newcommand{\abs}[1]{\left\lvert #1\right\rvert}
\newcommand{\B}{B_\varphi}
\newcommand{\m}{m_\varphi}
\newcommand{\K}{K_\varphi}
\newcommand{\KB}{K_{\mathrm B}}
\newcommand{\bc}{\beta_*}
\newcommand{\dd}{\mathrm d}
\title{Sharp exponential coercivity and an integral criterion for Lyapunov densities in reaction--diffusion systems with a balance law}
\author{%
  Redouane Douaifia\textsuperscript{a}, Salem Abdelmalek\textsuperscript{b}\\[0.6em]
  \parbox{0.98\textwidth}{\centering\small\itshape
  \textnormal{(a)} National Higher School of Telecommunications and Information and Communication Technologies -- Abdelhafid Boussouf, Oran, Algeria\\[0.3em]
  \textnormal{(b)} Department of Mathematics, Laboratory (LAMIS), Echahid Cheikh Larbi Tebessi University, Tebessa, Algeria}}
\date{Preprint -- 8 December 2026}
\begin{document}
\maketitle
\begin{abstract}
For a balanced two-component reaction--diffusion system with distinct positive diffusion coefficients $a,b$, we characterize local integral densities whose functionals decrease along every admissible solution on the invariant strip $[0,M]\times[0,\infty)$. Necessity of the diffusion inequality follows from oscillatory initial profiles. We give an exact prescribed-factor criterion for multiplicatively separable densities, including their least normalized factor. For general densities, a partial Legendre transform and weighted Riccati inequalities imply the optimal exponential coercivity bound $\beta M\leq K_{\mathrm B}:=4ab/(a-b)^2$. Unlike separable densities, nonseparable densities attain the critical rate $\beta_*=K_{\mathrm B}/M$. At this rate, for positive nondecreasing doubling envelopes $G$, the upper bound $H(M,v)\leq C G(v)e^{\beta_*v}$ is attainable if and only if $\int^\infty G(v)^{-1/K_{\mathrm B}}\,dv<\infty$. Necessity uses a scale-dependent mixture of exponential and gamma weights; sufficiency uses an inverse Legendre transform and an integrable tail correction. For smooth envelopes with controlled logarithmic derivatives the construction gives exact asymptotics. Polynomial and arbitrarily many iterated logarithmic corrections follow as consequences, with strict threshold $K_{\mathrm B}$ at each successive order. These results concern the optimality of universal local monotone densities, rather than a blow-up or global existence threshold for the equations themselves.
\end{abstract}
\noindent\textbf{Keywords:} reaction--diffusion; Lyapunov densities; exponential coercivity; partial Legendre transform; integral criterion; critical growth.\par
\noindent\textbf{2020 MSC:} 35K57, 35B45, 35B40, 35K58.

\section{Introduction and related literature}\label{sec:intro}
Consider the Neumann system
\[
 u_t-a\Delta u=-f(u,v),\qquad v_t-b\Delta v=f(u,v),\qquad
 \partial_\nu u=\partial_\nu v=0,
\]
with $a,b>0$, nonnegative initial data, $f\geq0$ and $f(0,v)=0$. This one-way reaction system, motivated in part by the gas--liquid reaction models studied by Martin \cite{Martin1980}, has two basic a priori properties: the maximum principle bounds $u$ by its initial maximum, and the total spatial mass of $u+v$ is conserved. Unequal diffusivities nevertheless prevent a direct maximum principle for $u+v$. The question of how positivity and mass control can be converted into stronger a priori estimates is a central issue in reaction--diffusion theory; see the surveys of Pierre \cite{Pierre2010} and Kirane--Alsaedi--Ahmad \cite{KiraneAlsaediAhmad2019}.

\paragraph{From polynomial to exponential growth.}
The early work of Alikakos \cite{Alikakos1979} established $L^p$ estimates for reaction--diffusion systems. For the balanced system with a bounded consuming component, Masuda \cite{Masuda1983} treated polynomial nonlinearities, while Hollis--Martin--Pierre \cite{Hollis1987} developed a duality approach to global existence and boundedness. Haraux--Youkana \cite{HarauxYoukana1988} subsequently treated subexponential growth by means of a functional combining a weight in the bounded component with an exponential in the other component. These results illustrate how the choice of a priori estimate interacts with the growth of the reaction term.

The exponential Lyapunov construction of Barabanova \cite[Proposition 2, pp.~828--829]{Barabanova1994} is a direct starting point for the present work. For the reaction $u\phi(v)$ with $0\leq\phi(v)\leq e^{\alpha v}$, the classical weight, up to a positive normalization, has the form
\[
 g_C(u)=\left(\frac{C}{C-u}\right)^{K_{\mathrm B}},\qquad
 K_{\mathrm B}=\frac{4ab}{(a-b)^2},\qquad a\ne b.
\]
Combined with an exponential factor in $v$, it yields a sufficient global-existence condition of the form $\alpha\|u_0\|_\infty<2K_{\mathrm B}/N$. The role of this diffusion-dependent constant is fundamental here: rather than seeking only another sufficient condition, we ask whether it expresses an intrinsic obstruction to the construction of regular, state-dependent, monotone densities.

Other approaches to exponential reactions include the whole-space ignition result of Herrero--Lacey--Vel\'azquez \cite{Herrero1998} and the work of Kanel--Kirane \cite{KanelKirane2000} under specified diffusion and invariant-region assumptions. The latter includes settings beyond a smallness restriction of Barabanova's form. Rebiai--Benachour \cite{RebiaiBenachour2010} studied systems with consuming and producing terms $-f$ and $g$, respectively, allowing generalized exponential growth $e^{\alpha v^\gamma}$, $\gamma\geq1$, under a compensating comparison condition $g(u,v)\leq\psi(v)f(u,v)$. The compensation is significant: in the strictly balanced case $g=f$, it does not provide the same control for $\gamma>1$. Related Lyapunov constructions and invariant-region arguments occur in \cite{KouachiYoukana2001,Rebiai2011,AbdelmalekKiraneYoukana2013,BenachourRebiai2018}, and a growing-domain extension of Barabanova's approach is studied in \cite{Douaifia2021}. The different diffusion matrices, reaction structures, domains and boundary conditions in these results must be distinguished when comparing thresholds.

\paragraph{Polynomial Lyapunov functionals and energy methods.}
An important complementary direction is the construction of weighted homogeneous polynomial densities. Kouachi \cite{Kouachi2001} developed a binomially weighted polynomial construction for two-component systems, and Abdelmalek--Kouachi \cite{AbdelmalekKouachi2007} extended this construction to an arbitrary number of components, also treating mixed boundary conditions. In both settings the weights are chosen to control the diffusion quadratic forms and the reaction contribution. Sharma \cite{Sharma2021} employed the polynomial construction of Abdelmalek--Kouachi to establish global existence and uniform bounds for systems with mass transport type boundary conditions. Subsequent $L^p$-energy constructions, including those in the work of Morgan--Tang \cite{MorganTang2020,MorganTang2023} and Fitzgibbon--Morgan--Tang--Yin \cite{Fitzgibbon2021}, combine related polynomial ideas with structural intermediate-sum conditions or more general diffusion and boundary couplings. Further developments address critical growth rates \cite{SunTangYang2023} and nonlocal diffusion and diffusive limits \cite{AlamMorgan2025}. These later applications and refinements should be distinguished from the earlier construction and its extension to $m$ components. Their purpose is primarily to obtain a priori estimates for particular classes of systems. Our purpose is instead to determine which growth rates and endpoint envelopes are possible for a single compatible density on an entire invariant strip. In particular, polynomial estimates of arbitrary fixed degree do not by themselves imply the existence of a density with a prescribed exponential coercivity rate.

\paragraph{Diffusive convexity and entropy structures.}
The diffusion-dependent convexity condition used here is classical: Fitzgibbon--Hollis--Morgan \cite[Definition 3.3]{Fitzgibbon1997} use $D$-diffusive convexity in their stability analysis. In general, the sign of the diffusion contribution is determined by the quadratic form associated with the Hessian of a density and the diffusion matrix. For a constant diagonal diffusion matrix $D=\operatorname{diag}(a,b)$, the relevant condition is
\[
 \frac{D\nabla^2H+\nabla^2H D}{2}\succeq0.
\]
The entropy literature also provides matrix criteria for entropy structures, notably Chen--J\"ungel \cite{ChenJungel2021}. The recent preprint of Chen--J\"ungel--Zhang \cite{ChenJungelZhang2026} studies the construction and obstructions to the existence of entropies for two-species cross-diffusion systems. Its convex symmetrization condition is distinct from our inequality: for a constant diagonal matrix with distinct entries, symmetry of the Hessian times the diffusion matrix forces the mixed Hessian entry to vanish. Our setting permits nonsymmetric products with nonnegative quadratic form and imposes a one-way reaction inequality on an unbounded strip. Here multiplicative separability means a product, not the additive separability often used in entropy theory.

\paragraph{Scope of the optimality problem.}
The optimality of a Lyapunov construction is not the same as the optimality of a PDE continuation criterion. Pierre \cite[p.~431]{Pierre2010} discusses limitations of heat-kernel methods, not an obstruction for all local Lyapunov densities. Similarly, finite-time blow-up examples for other mass-dissipative systems \cite{PierreSchmitt1997} do not establish blow-up for the specific one-way Neumann model considered here. Our results address a restricted but precisely defined question: which regular densities can provide a nonincreasing integral for every admissible initial profile on $[0,M]\times[0,\infty)$, and what is the strongest exponential lower bound compatible with this requirement? For the density classification we impose $H_u\geq H_v$ in addition to diffusion compatibility; these conditions are equivalent to universal monotonicity when the reaction is strictly positive in the interior. The characterization itself also covers reactions with zeros, as stated in Section~\ref{sec:characterization}.

\paragraph{Main contributions.}
The results of this paper are as follows.
\begin{enumerate}
\item We characterize universal monotonicity by necessary and sufficient pointwise reaction and diffusion inequalities (Theorem~\ref{thm:characterization}). In particular, necessity of the diffusion condition follows from highly oscillatory admissible initial profiles.
\item We derive an exact criterion for multiplicatively separable densities with a prescribed second factor, and identify the least normalized first factor (Theorem~\ref{thm:product} and Proposition~\ref{prop:minimal}). This also gives a converse to the classical exponential construction within the product class.
\item For general compatible densities we prove the sharp exponential coercivity bound $\beta M\leq K_{\mathrm B}$. We show that the critical rate $\beta_*=K_{\mathrm B}/M$ is attained by nonseparable densities, whereas it is excluded for positive product densities (Corollary~\ref{cor:attainment}).
\item At the critical rate we establish a necessary and sufficient integral test for admissible upper envelopes at $u=M$, including nondecreasing doubling envelopes without smoothness (Theorems~\ref{thm:main} and \ref{thm:doubling}). This test yields the strict thresholds for polynomial and iterated logarithmic corrections and, for sufficiently regular envelopes, precise asymptotic equivalents.
\end{enumerate}
The principal analytic tools are a partial Legendre transform, weighted Riccati inequalities and a regularized singular dual profile. A final application to the PDE gives a sufficient exponential-growth condition for global existence and uniform-in-time boundedness, including a critical equality case in dimension one. All necessity assertions concern the specified class of local, time-independent densities and not gradient-dependent, time-dependent or solution-specific functionals.
\section{Setting and characterization of monotone integral functionals}
\label{sec:characterization}
\subsection{The problem and its invariant region}
Let $\Omega\subset\R^N$ be a nonempty bounded domain with boundary of class $C^{2+\theta}$, for some $\theta\in(0,1)$. We consider
\begin{equation}\label{eq:problem}
\begin{cases}
 u_t-a\Delta u=-f(u,v), & (t,x)\in(0,T)\times\Omega,\\
 v_t-b\Delta v= f(u,v), & (t,x)\in(0,T)\times\Omega,\\
 \partial_\nu u=\partial_\nu v=0, & (t,x)\in(0,T)\times\partial\Omega,\\
 u(0,x)=u_0(x),\quad v(0,x)=v_0(x), & x\in\Omega,
\end{cases}
\end{equation}
where $a,b>0$ and $\nu$ is the unit outward normal. Throughout this section we assume
\begin{equation}\label{eq:fassumptions}
 f\in C^1([0,\infty)^2),\qquad f\geq0,\qquad f(0,v)=0\quad(v\geq0).
\end{equation}
Here and below, regularity on a closed set means that the indicated derivatives extend continuously to its boundary. Fix $M>0$ and define
\begin{equation}\label{eq:strip}
 \RM=[0,M]\times[0,\infty),\qquad \RM^\circ=(0,M)\times(0,\infty).
\end{equation}
We call initial data admissible if they are of class $C^{2+\theta}(\overline\Omega)$, satisfy the Neumann compatibility condition, and take values in $\RM$. It is sufficient for the necessity arguments below that this class contain constants and smooth functions which are constant in a neighborhood of the boundary.

Extend $f$ to $\mathbb R^2$ by $\widetilde f(r,s)=f(r^+,s^+)$, where $r^+=\max\{r,0\}$. This extension is locally Lipschitz, nonnegative and vanishes when $r\leq0$; its reaction vector is quasipositive. Standard local semigroup theory (see \cite{Henry1981,Stewart1980}) gives a unique maximal solution for the admissible data; it is classical for positive times. Quasipositivity and the maximum principle imply
\begin{equation}\label{eq:invariance}
 0\leq u(t,x)\leq M,\qquad v(t,x)\geq0,
 \qquad 0\leq t<T_{\max}.
\end{equation}
Indeed, the reaction in the first equation is nonpositive on the nonnegative quadrant and vanishes at $u=0$, while that of the second equation is nonnegative. Consequently $u$ is bounded above by the maximum of its initial value, and $v$ is bounded below by the minimum of its initial value.

Integrating the two equations and using the boundary conditions also gives
\begin{equation}\label{eq:mass}
 \int_\Omega(u(t)+v(t))\,dx=\int_\Omega(u_0+v_0)\,dx,
\end{equation}
and
\begin{equation}\label{eq:reaction-mass}
 \int_0^t\!\int_\Omega f(u(s,x),v(s,x))\,dx\,ds
 =\int_\Omega u_0\,dx-\int_\Omega u(t)\,dx
 \leq M\abs{\Omega}.
\end{equation}
The characterization to follow uses the invariant strip but does not require a prescribed growth bound on $f$.

\subsection{The differential identity}
Let $H\in C^2(\RM;\R)$ and introduce
\begin{equation}\label{eq:functional}
 \LH(t)=\int_\Omega H(u(t,x),v(t,x))\,dx.
\end{equation}
At this stage neither positivity nor coercivity of $H$ is imposed: only monotonicity is at issue. For a classical solution, differentiation and the chain rule yield
\begin{align*}
 \LH'(t)
 &=\int_\Omega(H_u u_t+H_v v_t)\,dx\\
 &=a\int_\Omega H_u\Delta u\,dx
   +b\int_\Omega H_v\Delta v\,dx
   +\int_\Omega(H_v-H_u)f(u,v)\,dx.
\end{align*}
Green's formula and the Neumann conditions imply
\begin{align*}
 a\int_\Omega H_u\Delta u\,dx
 &=-a\int_\Omega\nabla H_u\cdot\nabla u\,dx\\
 &=-a\int_\Omega\left(H_{uu}\abs{\nabla u}^2
       +H_{uv}\nabla u\cdot\nabla v\right)dx,\\
 b\int_\Omega H_v\Delta v\,dx
 &=-b\int_\Omega\nabla H_v\cdot\nabla v\,dx\\
 &=-b\int_\Omega\left(H_{uv}\nabla u\cdot\nabla v
       +H_{vv}\abs{\nabla v}^2\right)dx.
\end{align*}
Thus
\begin{equation}\label{eq:identity}
 \LH'(t)=-\mathcal D_H(t)+\mathcal J_H(t),
\end{equation}
where
\begin{align}
 \mathcal D_H(t)&=\int_\Omega\left[aH_{uu}\abs{\nabla u}^2
 +(a+b)H_{uv}\nabla u\cdot\nabla v+bH_{vv}\abs{\nabla v}^2\right]dx,\label{eq:dissipation}\\
 \mathcal J_H(t)&=\int_\Omega (H_v-H_u)f(u,v)\,dx.\label{eq:reaction}
\end{align}
All derivatives of $H$ under the integrals are evaluated at $(u(t,x),v(t,x))$. Let $D=\operatorname{diag}(a,b)$ and set
\begin{equation}\label{eq:matrix}
 \AH(u,v)=\frac{D\nabla^2 H(u,v)+\nabla^2H(u,v)D}{2}
 =\begin{pmatrix}
 aH_{uu}&\frac{a+b}{2}H_{uv}\\[3pt]
 \frac{a+b}{2}H_{uv}&bH_{vv}
 \end{pmatrix}.
\end{equation}
With $Z_j=(\partial_{x_j}u,\partial_{x_j}v)^T$ for $j=1,\ldots,N$, the diffusion contribution has the representation
\begin{equation}\label{eq:diff-matrix}
 \mathcal D_H(t)=\sum_{j=1}^N\int_\Omega Z_j^T\AH(u,v)Z_j\,dx.
\end{equation}
The symmetrized matrix in \eqref{eq:matrix} is the one that determines the sign of the quadratic form. In particular, diffusion compatibility is equivalent to its positive semidefiniteness. This is the differential condition underlying the notion of $D$-diffusive convexity in \cite{Fitzgibbon1997}.

\subsection{A necessary and sufficient condition}
\begin{theorem}[Characterization of monotone integral densities]\label{thm:characterization}
Assume \eqref{eq:fassumptions}, let $M>0$, and fix $H\in C^2(\RM;\R)$. The following statements are equivalent.
\begin{enumerate}
 \item For every admissible initial pair, the functional \eqref{eq:functional} is nonincreasing on the maximal classical existence interval of its corresponding solution.
 \item At every point of $\RM$, the reaction condition
 \begin{equation}\label{eq:reaction-cond}
 (H_u-H_v)f(u,v)\geq0
 \end{equation}
 and the diffusion conditions
 \begin{equation}\label{eq:diag-cond}
 H_{uu}\geq0,\qquad H_{vv}\geq0,
 \end{equation}
 \begin{equation}\label{eq:det-cond}
 4abH_{uu}H_{vv}\geq(a+b)^2H_{uv}^2
 \end{equation}
 hold.
\end{enumerate}
If, in addition,
\begin{equation}\label{eq:strict-f}
 f(u,v)>0\qquad\text{for all }u>0,\ v>0,
\end{equation}
then \eqref{eq:reaction-cond} is equivalent to $H_u\geq H_v$ throughout $\RM$.
\end{theorem}
\begin{proof}
\emph{Sufficiency.} Assume \eqref{eq:reaction-cond}--\eqref{eq:det-cond}. The symmetric matrix $\AH$ in \eqref{eq:matrix} has nonnegative diagonal entries and determinant
\[
 \det\AH=abH_{uu}H_{vv}-\frac{(a+b)^2}{4}H_{uv}^2\geq0.
\]
It is therefore positive semidefinite. By \eqref{eq:diff-matrix}, $\mathcal D_H(t)\geq0$, whereas \eqref{eq:reaction-cond} gives $\mathcal J_H(t)\leq0$. It follows from \eqref{eq:identity} that $\LH'(t)\leq0$ on the classical existence interval. Continuity of the functional at $t=0$ gives the asserted monotonicity on the whole interval.

\medskip
\emph{Justification at the initial time.} Let $X=C(\overline\Omega)^2$ and let $\mathcal A=\operatorname{diag}(a\Delta_N,b\Delta_N)$ generate the strongly continuous Neumann heat semigroup $S(t)$ on $X$. The smooth compatible data used in the necessity tests belong to its generator domain. For $U=(u,v)^T$ and $\widetilde F=(-\widetilde f,\widetilde f)^T$, the mild formulation gives
\[
 \frac{U(t)-U_0}{t}=\frac{S(t)U_0-U_0}{t}
 +\frac1t\int_0^t S(t-s)\widetilde F(U(s))\,\dd s
 \longrightarrow \mathcal A U_0+\widetilde F(U_0)
\]
in $X$ as $t\downarrow0$. For the integral term this follows from strong continuity, local boundedness and continuity of $\widetilde F(U(t))$; the first term follows from the definition of the generator. The chain rule followed by integration by parts on $U_0$ gives \eqref{eq:identity} at $t=0^+$ without requiring convergence of gradients. Constants and the compactly supported perturbations used below lie in the indicated domain.

\medskip
\emph{Necessity of the reaction condition.} Suppose that the monotonicity assertion holds. Fix an arbitrary $(r,s)\in\RM^\circ$. Consider the spatially constant initial data $u_0=r$ and $v_0=s$. By uniqueness, the corresponding solution is spatially constant and solves
\[
 U'=-f(U,V),\qquad V'=f(U,V),\qquad (U(0),V(0))=(r,s).
\]
The functional along this solution reduces to $\LH(t)=\abs{\Omega}H(U(t),V(t))$. Hence its right derivative at zero is
\[
 \LH'(0^+)=\abs{\Omega}(H_v(r,s)-H_u(r,s))f(r,s).
\]
Since a nonincreasing differentiable function has nonpositive right derivative at zero, we deduce \eqref{eq:reaction-cond} at $(r,s)$. The point is arbitrary; continuity extends the inequality to all of $\RM$.

\medskip
\emph{Necessity of diffusion compatibility.} Suppose, by contradiction, that $\AH$ fails to be positive semidefinite at some point of $\RM^\circ$. There exist $(r,s)\in\RM^\circ$ and a unit vector $Z=(\xi,\eta)^T\in\R^2$ such that
\[
 Z^T\AH(r,s)Z=-2\delta<0
\]
for a suitable $\delta>0$. Since $H\in C^2(\RM)$, there is a radius $\rho>0$ such that the compact ball $\mathcal C=\overline{B_\rho((r,s))}$ is contained in $\RM^\circ$ and
\begin{equation}\label{eq:negative-direction}
 Z^T\AH(u,v)Z\leq-\delta\qquad ((u,v)\in\mathcal C).
\end{equation}
Choose a nonzero cut-off function $\chi\in C_c^\infty(\Omega)$, with $0\leq\chi\leq1$. For each positive integer $k$, set
\begin{equation}\label{eq:oscillation}
 \psi_k(x)=\chi(x)\sin(kx_1).
\end{equation}
Fix $0<\varepsilon<\rho$, independently of $k$, and define
\begin{equation}\label{eq:initial-oscillations}
 \begin{pmatrix}u_{0,k}(x)\\v_{0,k}(x)\end{pmatrix}
 =\begin{pmatrix}r\\s\end{pmatrix}+\varepsilon Z\psi_k(x).
\end{equation}
Because $\abs{\psi_k}\leq1$ and $\abs{Z}=1$, all these initial profiles take values in $\mathcal C$. They are strictly positive, the first component is strictly below $M$, and both are constant near $\partial\Omega$. Thus the initial profiles are admissible and satisfy the Neumann compatibility conditions, regardless of the value of $k$.

Their key property is that the spatial gradients become arbitrarily large although their values remain in the same compact set. Indeed,
\[
 \nabla\psi_k=\sin(kx_1)\nabla\chi+k\chi\cos(kx_1)e_1,
\]
where $e_1$ denotes the first coordinate vector. Expanding the square and integrating gives
\begin{align*}
 \frac{\norm{\nabla\psi_k}_{L^2(\Omega)}^2}{k^2}
 &=\int_\Omega\chi^2\cos^2(kx_1)\,dx\\
 &\quad+\frac{2}{k}\int_\Omega\chi\partial_{x_1}\chi\sin(kx_1)\cos(kx_1)\,dx\\
 &\quad+\frac{1}{k^2}\int_\Omega\abs{\nabla\chi}^2\sin^2(kx_1)\,dx.
\end{align*}
The last two terms tend to zero by boundedness of the corresponding integrals. By the identity $\cos^2 z=(1+\cos(2z))/2$ and the Riemann--Lebesgue lemma applied to the zero extension of $\chi^2$,
\[
 \int_\Omega\chi^2\cos^2(kx_1)\,dx\longrightarrow\frac12\int_\Omega\chi^2\,dx.
\]
Consequently,
\begin{equation}\label{eq:gradient-growth}
 \lim_{k\to\infty}\frac{\norm{\nabla\psi_k}_{L^2(\Omega)}^2}{k^2}
 =\frac12\norm{\chi}_{L^2(\Omega)}^2>0.
\end{equation}

Let $(u_k,v_k)$ be the solution issued from \eqref{eq:initial-oscillations}. At time zero we have $\nabla u_{0,k}=\varepsilon\xi\nabla\psi_k$ and $\nabla v_{0,k}=\varepsilon\eta\nabla\psi_k$. Formula \eqref{eq:diff-matrix} and inequality \eqref{eq:negative-direction} therefore imply
\begin{align}
 \mathcal D_{H,k}(0)
 &=\varepsilon^2\int_\Omega Z^T\AH(u_{0,k},v_{0,k})Z\abs{\nabla\psi_k}^2\,dx\notag\\
 &\leq-\delta\varepsilon^2\norm{\nabla\psi_k}_{L^2(\Omega)}^2.\label{eq:bad-diffusion}
\end{align}
In contrast, the reaction contribution is uniformly bounded with respect to $k$. In fact the continuous function $(H_v-H_u)f$ is bounded on $\mathcal C$. Thus, with
\[
 C_*=\abs{\Omega}\max_{(u,v)\in\mathcal C}\abs{(H_v-H_u)f(u,v)},
\]
we have
\begin{equation}\label{eq:reaction-bound}
 \abs{\mathcal J_{H,k}(0)}\leq C_*.
\end{equation}
Combining \eqref{eq:bad-diffusion} and \eqref{eq:reaction-bound} yields
\begin{equation}\label{eq:positive-derivative}
 -\mathcal D_{H,k}(0)+\mathcal J_{H,k}(0)
 \geq\delta\varepsilon^2\norm{\nabla\psi_k}_{L^2(\Omega)}^2-C_*.
\end{equation}
By \eqref{eq:gradient-growth} the right-hand side is strictly positive for sufficiently large $k$. Fix any such $k$. The right derivative of $\LH$ at zero is strictly positive by the preceding semigroup argument, contradicting nonincrease.

This proves positive semidefiniteness on $\RM^\circ$. By continuity and the closedness of the positive semidefinite cone, $\AH\succeq0$ also on the boundary of $\RM$. The principal minors of \eqref{eq:matrix} yield exactly \eqref{eq:diag-cond} and \eqref{eq:det-cond}.

Finally, under \eqref{eq:strict-f}, division of \eqref{eq:reaction-cond} by $f$ in $\RM^\circ$ gives $H_u\geq H_v$ there. Continuity gives the same inequality on $\RM$, completing the proof.
\end{proof}

\begin{remark}[Quantifiers and locality]\label{rem:quantifiers}
The necessity argument uses a \emph{fixed} reaction rate $f$; there is no need to replace it by the zero reaction or to vary its amplitude. It is the freedom to choose arbitrarily oscillatory admissible initial profiles that makes the diffusion inequality necessary. The reaction is controlled on a fixed compact set, while the unfavorable diffusion contribution is of order $k^2$. A common time of existence for all the oscillatory profiles is not required: after fixing one sufficiently large $k$, a positive local existence interval suffices. If monotonicity is required only along one given solution or for a class with a uniform bound on initial gradients, this necessity argument does not apply as stated.
\end{remark}

\begin{corollary}[Ordinary convexity]\label{cor:convexity}
Under the conditions of Theorem~\ref{thm:characterization}, every density whose integral is nonincreasing for all admissible initial data is convex on $\RM$. If $a=b$, diffusion compatibility is precisely ordinary convexity. If $a\ne b$, ordinary convexity need not imply diffusion compatibility.
\end{corollary}
\begin{proof}
Since $(a+b)^2/(4ab)\geq1$, inequalities \eqref{eq:diag-cond}--\eqref{eq:det-cond} imply $H_{uu}H_{vv}\geq H_{uv}^2$ and $H_{uu},H_{vv}\geq0$. Thus $\nabla^2H$ is positive semidefinite. If $a=b$, $\AH=a\nabla^2H$. For a counterexample when $a\ne b$, take $H(u,v)=(u+v)^2$. Its Hessian is positive semidefinite, but $\det\AH=4ab-(a+b)^2=-(a-b)^2<0$.
\end{proof}

\section{The exponential class and the Barabanova threshold}
\label{sec:exponential}
For the PDE interpretation of the density results we assume $a\ne b$ and \eqref{eq:strict-f}, in addition to \eqref{eq:fassumptions}. Introduce the constants
\begin{equation}\label{eq:constants}
 A=\frac{(a+b)^2}{4ab}>1,
 \qquad c=A-1,\qquad \KB=\frac1c=\frac{4ab}{(a-b)^2},\qquad \bc=\frac{\KB}{M}.
\end{equation}
Throughout the density analysis we call $H\in C^2(\RM)$ \emph{compatible} when
\begin{equation}\label{eq:compat}
 H_u\geq H_v,\quad H_{uu},H_{vv}\geq0,\quad H_{uu}H_{vv}\geq A H_{uv}^2.
\end{equation}
By Theorem~\ref{thm:characterization}, this is equivalent to universal monotonicity under strict interior positivity of the reaction. All results on densities below require only compatibility, regardless of the particular PDE. We first restrict attention to
\begin{equation}\label{eq:exp-density}
 H(u,v)=g(u)e^{\beta v},\qquad \beta>0,\qquad g\in C^2([0,M]),\quad g>0.
\end{equation}
\begin{theorem}[Sharp existence condition for exponential densities]\label{thm:exponential}
There exists a positive $g\in C^2([0,M])$ such that the integral of \eqref{eq:exp-density} is nonincreasing along every admissible classical solution if and only if
\begin{equation}\label{eq:barabanova-threshold}
 \beta M<\KB.
\end{equation}
More precisely, a given positive $g$ has this property if and only if
\begin{equation}\label{eq:exp-conditions}
 \frac{g'}{g}\geq\beta,\qquad gg''\geq A(g')^2\quad\text{on }[0,M].
\end{equation}
\end{theorem}
\begin{proof}
The derivatives of $H$ are
\[
 H_u=g'e^{\beta v},\quad H_v=\beta ge^{\beta v},\quad
 H_{uu}=g''e^{\beta v},\quad H_{uv}=\beta g'e^{\beta v},\quad
 H_{vv}=\beta^2ge^{\beta v}.
\]
The reaction condition of Theorem~\ref{thm:characterization}, since $f>0$ in the interior, becomes $g'\geq\beta g$. Substitution into the determinant inequality and cancellation of the strictly positive factor $\beta^2e^{2\beta v}$ yield $4abgg''\geq(a+b)^2(g')^2$. The diagonal conditions follow: $H_{vv}>0$, and the latter inequality implies $g''>0$, since $g'\geq\beta g>0$. This proves the equivalence with \eqref{eq:exp-conditions}.

Set $y=g'/g$. Then $y\in C^1([0,M])$ and $y\geq\beta>0$. Since $y'=g''/g-y^2$, the second inequality in \eqref{eq:exp-conditions} becomes
\begin{equation}\label{eq:exp-riccati}
 y'\geq(A-1)y^2=\frac{y^2}{\KB}.
\end{equation}
Dividing by $y^2$ and integrating the resulting reciprocal inequality gives
\[
 0<\frac{1}{y(M)}\leq\frac{1}{y(0)}-\frac{M}{\KB}
 \leq\frac1\beta-\frac{M}{\KB}.
\]
The right-hand side must be strictly positive. This proves necessity of \eqref{eq:barabanova-threshold}.

Conversely, suppose \eqref{eq:barabanova-threshold} holds. Choose a constant $C$ with $M<C\leq\KB/\beta$ and set
\begin{equation}\label{eq:exp-construction}
 g_C(u)=\left(\frac{C}{C-u}\right)^{\KB}.
\end{equation}
It is positive and smooth on $[0,M]$. Direct differentiation shows
\[
 \frac{g_C'}{g_C}=\frac{\KB}{C-u}\geq\frac{\KB}{C}\geq\beta,
 \qquad \frac{g_Cg_C''}{(g_C')^2}=1+\frac1{\KB}=A.
\]
Thus both inequalities in \eqref{eq:exp-conditions} hold, establishing sufficiency.
\end{proof}

\begin{remark}[Interpretation of sharpness]\label{rem:sharpness}
The weight in \eqref{eq:exp-construction} is the classical weight of Barabanova \cite{Barabanova1994}. Her construction already establishes the sufficient direction for the reaction considered there. The point of Theorem~\ref{thm:exponential} is the converse for an arbitrary positive regular factor and a fixed strictly positive interior reaction rate, when the density must be monotone for every admissible profile. At the critical value $\beta M=\KB$, the solution of the equality in \eqref{eq:exp-riccati} with $y(0)=\beta$ is $y(u)=\KB/(M-u)$; its associated weight is singular at $u=M$. The strict inequality in \eqref{eq:barabanova-threshold} is therefore essential for a regular density on the closed strip. A singular density on a smaller open strip is not covered by this result.
\end{remark}

\section{Multiplicatively separable Lyapunov densities}
\label{sec:product}
The preceding analysis leaves the exponential factor fixed. We now allow both factors to vary and consider
\begin{equation}\label{eq:product-density}
 H(u,v)=g(u)\varphi(v),\qquad g\in C^2([0,M]),\quad g>0,
\end{equation}
where the prescribed factor satisfies
\begin{equation}\label{eq:phi-assumptions}
 \varphi\in C^2([0,\infty)),\qquad \varphi(v)>0,\quad\varphi'(v)>0
 \quad(v\geq0).
\end{equation}
The latter assumption means strict positivity of the derivative, not merely strict monotonicity of the function. The distinction is needed to define the curvature ratio below without singular denominators.

The derivatives of $H$ are $H_u=g'\varphi$, $H_v=g\varphi'$, $H_{uu}=g''\varphi$, $H_{uv}=g'\varphi'$, and $H_{vv}=g\varphi''$. Theorem~\ref{thm:characterization} gives the reaction inequality
\begin{equation}\label{eq:product-reaction}
 \frac{g'(u)}{g(u)}\geq\frac{\varphi'(v)}{\varphi(v)}\quad((u,v)\in\RM),
\end{equation}
and the diffusion inequalities
\begin{equation}\label{eq:product-diffusion}
 g''\geq0,\quad\varphi''\geq0,\qquad
 4abgg''\varphi\varphi''\geq(a+b)^2(g')^2(\varphi')^2.
\end{equation}
Condition \eqref{eq:product-reaction} implies $g'>0$. Consequently, under these sign conditions the determinant inequality can be written as
\begin{equation}\label{eq:relative-curvature}
 \frac{gg''}{(g')^2}\frac{\varphi\varphi''}{(\varphi')^2}\geq A.
\end{equation}
The first quotient depends only on $u$, and the second only on $v$. This separation suggests defining two scalar invariants of the prescribed factor.

\begin{definition}\label{def:invariants}
For $\varphi$ satisfying \eqref{eq:phi-assumptions}, set
\begin{equation}\label{eq:B-m}
 \B=\sup_{v\geq0}\frac{\varphi'(v)}{\varphi(v)},\qquad
 \m=\inf_{v\geq0}\frac{\varphi(v)\varphi''(v)}{(\varphi'(v))^2}.
\end{equation}
The quantities are understood in the extended real sense when necessary. In particular $\B>0$, but it may be infinite; $\m$ may be negative or equal to $-\infty$.
\end{definition}
The logarithmic slope $\B$ governs the reaction inequality, whereas the lower relative curvature $\m$ governs the diffusion condition. We first establish a universal restriction on the latter quantity.

\begin{lemma}[Upper bound on uniform relative curvature]\label{lem:m-bound}
Every factor $\varphi$ satisfying \eqref{eq:phi-assumptions} satisfies $\m\leq1$.
\end{lemma}
\begin{proof}
Suppose instead that $\m>1$. Then there is some $\delta>0$ such that
\[
 \frac{\varphi\varphi''}{(\varphi')^2}\geq1+\delta\quad\text{on }[0,\infty).
\]
Set $z=\varphi'/\varphi>0$. Then
\[
 z'=\frac{\varphi''}{\varphi}-z^2
 =\left(\frac{\varphi\varphi''}{(\varphi')^2}-1\right)z^2\geq\delta z^2.
\]
Integrating $(1/z)'\leq-\delta$ gives
\[
 0<\frac1{z(v)}\leq\frac1{z(0)}-\delta v
 \qquad(v\geq0).
\]
The right-hand side is nonpositive for sufficiently large $v$, a contradiction. Hence $\m\leq1$.
\end{proof}

\begin{theorem}[Exact construction criterion for a prescribed factor]\label{thm:product}
Let $\varphi$ satisfy \eqref{eq:phi-assumptions}. Let $a\ne b$ and $M>0$. There exists a positive $g\in C^2([0,M])$ such that $g(u)\varphi(v)$ is compatible if and only if
\begin{equation}\label{eq:product-criterion}
 \B<\infty,\qquad 0<\m\leq1,\qquad
 M\B<\frac{\m}{A-\m}.
\end{equation}
When these conditions hold, define
\begin{equation}\label{eq:Kphi}
 \K=\frac{\m}{A-\m}.
\end{equation}
The complete class of admissible positive factors $g$ is characterized by
\begin{equation}\label{eq:all-g}
 y=\frac{g'}g\geq\B,\qquad y'\geq\frac{y^2}{\K}\quad\text{on }[0,M].
\end{equation}
In particular, an explicit admissible factor is
\begin{equation}\label{eq:product-explicit}
 g_C(u)=\left(\frac{C}{C-u}\right)^{\K},
 \qquad M<C\leq\frac{\K}{\B}.
\end{equation}
\end{theorem}
\begin{proof}
\emph{Necessity.} Suppose $g$ is admissible. By \eqref{eq:product-reaction}, for every $u\in[0,M]$,
\[
 \frac{g'(u)}{g(u)}\geq\sup_{v\geq0}\frac{\varphi'(v)}{\varphi(v)}=\B.
\]
In particular $0<\B\leq g'(0)/g(0)<\infty$. Since $g'>0$ and $\varphi'>0$, the right-hand side of the determinant inequality in \eqref{eq:product-diffusion} is strictly positive. Together with the diagonal inequalities, this forces $g''>0$ and $\varphi''>0$ at every point. Fixing $u=0$ in \eqref{eq:relative-curvature} therefore gives
\[
 \frac{\varphi(v)\varphi''(v)}{(\varphi'(v))^2}
 \geq A\frac{(g'(0))^2}{g(0)g''(0)}>0
 \qquad(v\geq0).
\]
It follows that $\m>0$. Lemma~\ref{lem:m-bound} yields $\m\leq1$. For each fixed $u$, taking the infimum in $v$ in \eqref{eq:relative-curvature} now gives
\begin{equation}\label{eq:g-curvature}
 \frac{gg''}{(g')^2}\geq\frac{A}{\m}.
\end{equation}
No attainment of the infimum is needed, since the factor involving $g$ is strictly positive and finite. Likewise the supremum defining $\B$ need not be attained.

Since $A>1\geq\m>0$, the constant $\K$ in \eqref{eq:Kphi} is well defined and positive. Setting $y=g'/g$ and using \eqref{eq:g-curvature}, we obtain
\[
 y'=\frac{g''}{g}-y^2\geq\left(\frac{A}{\m}-1\right)y^2=\frac{y^2}{\K}.
\]
Thus \eqref{eq:all-g} holds. Integration of the reciprocal inequality yields
\[
 0<\frac1{y(M)}\leq\frac1{y(0)}-\frac{M}{\K}
 \leq\frac1\B-\frac{M}{\K}.
\]
Consequently $M\B<\K$, as claimed.

\medskip
\emph{Sufficiency and characterization of all factors.} Assume \eqref{eq:product-criterion}. Since $\m>0$, we have $\varphi''>0$. If a positive regular factor satisfies \eqref{eq:all-g}, then $g'>0$ and
\[
 \frac{gg''}{(g')^2}=1+\frac{y'}{y^2}\geq1+\frac1\K=\frac{A}{\m}.
\]
In particular $g''>0$, and for all $(u,v)\in\RM$,
\[
 \frac{gg''}{(g')^2}\frac{\varphi\varphi''}{(\varphi')^2}
 \geq\frac{A}{\m}\m=A.
\]
Moreover $g'/g\geq\B\geq\varphi'/\varphi$, so the reaction condition holds. Theorem~\ref{thm:characterization} gives the required monotonicity. This proves that \eqref{eq:all-g} is sufficient for an individual factor as well as necessary.

It remains to verify existence of such a factor. The strict inequality in \eqref{eq:product-criterion} allows $C$ to be chosen as in \eqref{eq:product-explicit}. For this choice,
\[
 y(u)=\frac{\K}{C-u}\geq\frac{\K}{C}\geq\B,
 \qquad y'(u)=\frac{\K}{(C-u)^2}=\frac{y(u)^2}{\K}.
\]
Therefore \eqref{eq:all-g} holds, which completes the proof.
\end{proof}

\subsection{Pointwise minimality after normalization}
The exact criterion yields more than existence. It determines a distinguished admissible weight, in the sense of the pointwise order.

\begin{proposition}[Minimal normalized factor]\label{prop:minimal}
Assume \eqref{eq:product-criterion}. For every positive admissible factor $g$,
\begin{equation}\label{eq:min-bound}
 \frac{g(u)}{g(0)}\geq
 \left(1-\frac{\B}{\K}u\right)^{-\K}\quad(0\leq u\leq M).
\end{equation}
In particular the function
\begin{equation}\label{eq:gmin}
 g_{\min}(u)=\left(1-\frac{\B}{\K}u\right)^{-\K}
\end{equation}
is the unique least element in the pointwise order of the admissible factors normalized by $g(0)=1$. If an admissible normalized factor agrees with $g_{\min}$ at some $u_*>0$, then it agrees with it throughout $[0,u_*]$.
\end{proposition}
\begin{proof}
For an admissible $g$, Theorem~\ref{thm:product} gives $y=g'/g\geq\B>0$ and $(1/y)'\leq-1/\K$. Thus for every $u\in[0,M]$,
\[
 \frac1{y(u)}\leq\frac1{y(0)}-\frac{u}{\K}
 \leq\frac1\B-\frac{u}{\K}.
\]
The final expression is positive by \eqref{eq:product-criterion}. Taking reciprocals, we get
\[
 y(u)\geq\frac{\B}{1-\B u/\K}.
\]
Integrating from zero to $u$ gives
\[
 \log\frac{g(u)}{g(0)}\geq-\K\log\left(1-\frac{\B u}{\K}\right),
\]
which proves \eqref{eq:min-bound}. The factor in \eqref{eq:gmin} is the admissible explicit factor \eqref{eq:product-explicit} with $C=\K/\B$, and is normalized at zero. Hence it is the least normalized factor, and a least element of a pointwise partial order is unique. Finally, equality at $u_*$ forces the integral of the continuous nonnegative difference $y(u)-\B/(1-\B u/\K)$ over $[0,u_*]$ to vanish. That difference is zero throughout the interval, and integration, using the common normalization, gives the last assertion.
\end{proof}

\subsection{A universal upper bound for the construction threshold}
Since $m\mapsto m/(A-m)$ is strictly increasing on $(0,1]$, Lemma~\ref{lem:m-bound} gives
\begin{equation}\label{eq:K-bound}
 \K=\frac{\m}{A-\m}\leq\frac1{A-1}=\KB.
\end{equation}
Combining this with Theorem~\ref{thm:product}, every admissible product density in the stated class must satisfy
\begin{equation}\label{eq:universal-B-bound}
 M\sup_{v\geq0}\frac{\varphi'(v)}{\varphi(v)}<\frac{4ab}{(a-b)^2}.
\end{equation}
For a prescribed finite positive logarithmic slope $\B$, the largest possible value of $\K$ is $\KB$, realized when $\m=1$, and in particular by the exponential factor $\varphi(v)=e^{\B v}$. This is an optimality statement about a uniform curvature lower bound, not a uniqueness statement for exponential factors.

\begin{remark}[Other factors may attain the curvature bound]\label{rem:nonunique}
For example, if $0<\beta_1<\beta_2$, the factor $\varphi(v)=e^{\beta_1v}+e^{\beta_2v}$ has a convex logarithm: $(\log\varphi)''\geq0$. Its logarithmic derivative is positive and tends to $\beta_2$, and its relative curvature tends to $1$. Thus $\B=\beta_2$ and $\m=1$. It attains the same construction threshold as $e^{\beta_2 v}$, although it is not a single exponential.
\end{remark}

\begin{definition}
A positive density $H$ on $\RM$ is called exponentially coercive of rate $\beta>0$ if there exists $c_0>0$ such that
\begin{equation}\label{eq:coercivity}
 H(u,v)\geq c_0 e^{\beta v}\qquad ((u,v)\in\RM).
\end{equation}
\end{definition}

\subsection{Product densities without a monotonicity assumption on the second factor}
\begin{proposition}[Removal of the monotonicity hypothesis on the second factor]\label{prop:product}
Let $a,b>0$, $a\ne b$, $M,\beta>0$. There exist positive functions $g\in C^2([0,M])$ and $\varphi\in C^2([0,\infty))$ such that $H(u,v)=g(u)\varphi(v)$ satisfies \eqref{eq:compat} and \eqref{eq:coercivity} if and only if $\beta M<\KB$. No sign condition on $\varphi'$ is imposed.
\end{proposition}
\begin{proof}
Suppose such a product exists. Since $H_{vv}=g\varphi''\geq0$ and $g>0$, the function $\varphi$ is convex. The lower bound at $u=0$ gives $\varphi(v)\geq(c_0/g(0))e^{\beta v}$, so $\varphi(v)\to\infty$. A convex $C^1$ function with this growth has strictly positive derivative on a tail: if its nondecreasing derivative never became positive, the function would be nonincreasing. Choose $v_1\geq0$ so that $\varphi'(v)>0$ on $[v_1,\infty)$. On this tail set
\[
 z(v)=\frac{\varphi'(v)}{\varphi(v)},\qquad
 B_1=\sup_{v\geq v_1}z(v),\qquad
 m_1=\inf_{v\geq v_1}\frac{\varphi(v)\varphi''(v)}{\varphi'(v)^2}.
\]
The reaction inequality gives $y(u):=g'(u)/g(u)\geq z(v)>0$. In particular $0<B_1\leq y(0)<\infty$. The determinant inequality becomes, on the tail,
\begin{equation}\label{eq:productcond}
 \frac{gg''}{(g')^2}\frac{\varphi\varphi''}{(\varphi')^2}\geq A.
\end{equation}
Both factors are nonnegative by the diagonal conditions and strictly positive by the product bound. Fixing $u=0$ in \eqref{eq:productcond} proves $m_1>0$.

If $m_1>1$, then $z'\geq(m_1-1)z^2$ on the entire tail. Integrating the reciprocal derivative gives $0<1/z(v)\leq1/z(v_1)-(m_1-1)(v-v_1)$, an impossibility for large $v$. Hence $m_1\leq1$. Taking the infimum in $v$ in \eqref{eq:productcond}, with $u$ fixed, now gives
\[
 \frac{gg''}{(g')^2}\geq A/m_1\geq A,
 \qquad y'\geq c y^2,\qquad y\geq B_1.
\]
Integrating the reciprocal on the closed interval $[0,M]$ yields
\[
 0<1/y(M)\leq1/B_1-c M,
 \qquad MB_1<\KB.
\]
Finally, integration of $z\leq B_1$ on the tail gives $\varphi(v)\leq\varphi(v_1)e^{B_1(v-v_1)}$. Comparing with the exponential lower bound at $u=0$ and letting $v\to\infty$ gives $\beta\leq B_1$. Thus $\beta M<\KB$. The reverse implication follows from Theorem~\ref{thm:exponential}.
\end{proof}

\begin{remark}
The tail argument deliberately avoids dividing by $\varphi'$ at a possible zero of that derivative. The result does not remove the sign hypothesis from the prescribed-factor characterization there, which uses ratios involving $\varphi'$ on the whole half-line.
\end{remark}

\subsection{Rigidity for exponential densities with a variable coefficient}
\begin{proposition}[Rigidity of a variable exponential rate]\label{prop:rigidity}
Suppose $a,b>0$, $a\ne b$, and $B,\gamma\in C^2([0,M])$. If
\begin{equation}\label{eq:variable}
 H(u,v)=\exp(B(u)v+\gamma(u))
\end{equation}
satisfies \eqref{eq:compat} and \eqref{eq:coercivity} for some $\beta>0$, then $B$ is constant, $B\geq\beta$, and $BM<\KB$. In particular, the admissible density is necessarily multiplicatively separable.
\end{proposition}
\begin{proof}
For each fixed $u$, comparing the exponents in \eqref{eq:coercivity} and \eqref{eq:variable} as $v\to\infty$ gives $B(u)\geq\beta>0$. The reaction inequality gives
\[
 B'(u)v+\gamma'(u)\geq B(u)\qquad (v\geq0),
\]
so $B'\geq0$ and $\gamma'\geq B$. Write $G=B(u)v+\gamma(u)$, so $H=e^G$. Direct differentiation yields
\begin{align*}
 H_{uu}/H&=B''v+\gamma''+(B'v+\gamma')^2,\\
 H_{vv}/H&=B^2,\\
 H_{uv}/H&=B'+B(B'v+\gamma').
\end{align*}
The determinant condition in \eqref{eq:compat}, after division by $H^2$, therefore reads
\begin{equation}\label{eq:vardet}
 B^2\bigl(B''v+\gamma''+(B'v+\gamma')^2\bigr)
 \geq A\bigl(B'+B(B'v+\gamma')\bigr)^2.
\end{equation}
Fix $u\in(0,M)$, divide by $v^2$ for $v>0$, and let $v\to\infty$. We obtain $B^2(B')^2\geq A B^2(B')^2$. Since $A>1$ and $B>0$, this implies $B'(u)=0$. Hence $B$ is constant on the closed interval. The resulting density is $e^{\gamma(u)}e^{Bv}$ and Proposition~\ref{prop:product} applied with exponential rate $B$ gives $BM<\KB$.
\end{proof}

\subsection{Examples of prescribed second factors}
\paragraph{Example 1: A single exponential.}
For $\varphi(v)=e^{\beta v}$, $\beta>0$, one has $\B=\beta$ and $\m=1$. Theorem~\ref{thm:product} recovers Theorem~\ref{thm:exponential}, and Proposition~\ref{prop:minimal} gives the minimal normalized factor
\[
 g_{\min}(u)=\left(1-\frac{\beta u}{\KB}\right)^{-\KB}.
\]
This is the Barabanova weight with $C=\KB/\beta$.

\paragraph{Example 2: A shifted power.}
Let $\varphi(v)=(R+v)^p$, with $R>0$ and $p>1$. Then
\[
 \frac{\varphi'}\varphi=\frac{p}{R+v},\qquad
 \frac{\varphi\varphi''}{(\varphi')^2}=\frac{p-1}{p},
\]
so that $\B=p/R$, $\m=(p-1)/p$, and
\[
 \K=\frac{4ab(p-1)}{p(a-b)^2+4ab}.
\]
The exact condition becomes
\begin{equation}\label{eq:power-condition}
 \frac{pM}{R}<\frac{4ab(p-1)}{p(a-b)^2+4ab}.
\end{equation}
For fixed $p,M$, it can always be achieved by choosing $R$ sufficiently large. Thus the restriction does not forbid polynomial coercivity of arbitrary fixed order; it depends on the relative slope of the prescribed factor, not only on its growth at infinity. This observation is consistent with the classical use of polynomial estimates for balanced systems \cite{Kouachi2001}.

\paragraph{Example 3: A polynomial factor times an exponential.}
Let $\varphi(v)=(R+v)^p e^{\beta v}$, where $R,p,\beta>0$. With $z=\varphi'/\varphi$, we have
\[
 z=\beta+\frac{p}{R+v},\qquad z'=-\frac{p}{(R+v)^2}.
\]
Therefore
\[
 \frac{\varphi\varphi''}{(\varphi')^2}=1+\frac{z'}{z^2}
 =1-\frac{p}{[\beta(R+v)+p]^2}.
\]
The logarithmic slope is maximal at $v=0$, and the relative curvature is minimal there. Hence
\begin{equation}\label{eq:mixed-invariants}
 \B=\beta+\frac{p}{R},\qquad \m=1-\frac{p}{(\beta R+p)^2}.
\end{equation}
If $\m\leq0$, construction is impossible. Otherwise Theorem~\ref{thm:product} applies. For the same $\beta$, the additional power increases $\B$ and decreases $\m$ compared with a pure exponential, so that it imposes a stronger condition for monotonicity of the product integral. This comparison concerns the present conservative system; it need not apply unchanged to systems with source and damping terms or to differential inequalities allowing a positive remainder.

\paragraph{Example 4: Superexponential factors.}
For $\varphi(v)=e^{\beta v^q}$, $\beta>0$, $q>1$, the logarithmic derivative is $\beta qv^{q-1}$ for $v>0$ and is unbounded at infinity. Condition \eqref{eq:product-reaction} would force the finite number $g'(u)/g(u)$, at any fixed $u\in(0,M)$, to dominate this derivative for all $v>0$. This is impossible. In this example $\varphi'(0)=0$, and for some $q$ there may also be a loss of $C^2$ regularity at zero. The impossibility follows directly from the reaction inequality on the interior and does not require applying Theorem~\ref{thm:product} outside its hypotheses.

\medskip
\begin{center}
\small
\begin{tabular}{@{}lll@{}}
\toprule
Factor $\varphi(v)$ & $\B$ & $\m$\\
\midrule
$e^{\beta v}$ & $\beta$ & $1$\\[3pt]
$(R+v)^p$, $p>1$ & $p/R$ & $(p-1)/p$\\[3pt]
$(R+v)^p e^{\beta v}$ & $\beta+p/R$ & $1-p/(\beta R+p)^2$\\[3pt]
$e^{\beta_1v}+e^{\beta_2v}$, $0<\beta_1<\beta_2$ & $\beta_2$ & $1$\\
\bottomrule
\end{tabular}
\end{center}
\noindent The examples illustrate the independent roles of the logarithmic slope and the uniform relative curvature in the construction criterion.

\section{The critical boundary criterion: statement}\label{sec:main}
\begin{theorem}[Integral criterion at the critical rate]\label{thm:main}
Let $Q_0>1$ and $E\in C^2([Q_0,\infty))$ satisfy $E\geq1$ and, for constants $m,m_1>0$,
\begin{equation}\label{eq:Eass}
 0\leq h(q):=\frac{E'(q)}{E(q)}\leq\frac m q,
 \qquad |h'(q)|\leq\frac{m_1}{q^2}.
\end{equation}
The following statements are equivalent:
\begin{enumerate}
\item There is a compatible $H\in C^2(\RM)$ and positive constants $c_0,C_0$ such that
\begin{align}
 H(u,v)&\geq c_0e^{\bc v} &&((u,v)\in\RM),\label{eq:lower}\\
 H(M,v)&\leq C_0e^{\bc v}E(\bc v)^{\KB} &&(v\text{ sufficiently large}).\label{eq:upper}
\end{align}
\item The integral
\begin{equation}\label{eq:integral}
 \int_{Q_0}^\infty\frac{\dd q}{E(q)}<\infty
\end{equation}
converges.
\end{enumerate}
Moreover, when \eqref{eq:integral} holds, $H$ can be chosen with $H_u\geq H_v>0$, $\AH$ positive definite at every finite point, and
\begin{align}
 H(M,v)&\sim C_M e^{\bc v}E(\bc v)^{\KB},\label{eq:end-asymp}\\
 H(u,v)&\sim C_{\rm int}(1-u/M)^{-\KB}e^{\bc v}\qquad (0\leq u<M),\label{eq:int-asymp}
\end{align}
where $C_M,C_{\rm int}>0$ and the latter equivalence is locally uniform for $u<M$. In particular $H$ is nonseparable. If $E$ is $C^\infty$, the constructed $H$ is $C^\infty$ up to every finite boundary point.
\end{theorem}
The proof is given in Sections~\ref{sec:dual}--\ref{sec:inverse}. The necessity argument does not use the second-derivative bound on $h$ in \eqref{eq:Eass}; it only uses monotonicity and the first logarithmic derivative bound. Throughout the proof $Q\geq Q_0$ may be increased finitely many times, and generic positive constants may change from line to line. Unless specified otherwise, estimates are uniform in the bounded coordinate and independent of the large averaging parameter. The bound $h\leq m/q$ implies
\begin{equation}\label{eq:polyE}
 1\leq E(q)\leq C q^m,\qquad \log E(q)=O(1+\log q).
\end{equation}
No restriction of this form is imposed on the density $H$ apart from \eqref{eq:upper} at the endpoint. Exponentially growing envelopes $E$ are outside the stated criterion.

\section{Universal exponential bound and partial Legendre coordinates}\label{sec:dual}
Suppose a compatible density satisfies \eqref{eq:coercivity} for some $\beta>0$. Choose $0<\beta_0<\min\{\beta,\bc\}$ and $M<C<\KB/\beta_0$. Adding $\epsilon g_C(u)e^{\beta_0v}$ for $\epsilon>0$ preserves compatibility and the lower bound and ensures $H_{vv}>0$. If an upper envelope at rate $\bc$ is also assumed, with $E\geq1$, it is preserved after increasing the upper constant. We work with the modified density and need not send $\epsilon$ to zero. All constants in the ensuing proof may depend on it.
\subsection{Normalized transform}
For each $u$, $H_v(u,v)$ is strictly increasing and tends to $+\infty$ as $v\to\infty$ by convexity and \eqref{eq:coercivity}. Choose $p_0>\max\{0,\max_{[0,M]}H_v(u,0)\}$. For $p\geq p_0$ there is a unique $V(u,p)>0$ satisfying $H_v(u,V)=p$. Define
\begin{equation}\label{eq:psi}
 \Psi(u,p)=\sup_{v\geq0}\{pv-H(u,v)\}=pV(u,p)-H(u,V(u,p)).
\end{equation}
The implicit function theorem gives $V\in C^1$ and the transform is $C^2$. At $u=0,M$ this follows by local $C^2$ extension of $H$ across the boundary, preserving $H_{vv}>0$ in a sufficiently small neighborhood of the point. For example, a local linear combination of reflected values with coefficients matching derivatives of order zero, one and two gives such an extension; no compatibility outside the strip is used. All derivative formulas below hold up to the boundary by continuity:
\begin{align}
 \Psi_u&=-H_u,&\Psi_p&=V,&\Psi_{pp}&=1/H_{vv},\label{eq:der1}\\
 \Psi_{up}&=-H_{uv}/H_{vv},&\Psi_{uu}&=-H_{uu}+H_{uv}^2/H_{vv}.\label{eq:der2}
\end{align}
The derivatives of $H$ on the right are evaluated at $(u,V(u,p))$. By \eqref{eq:compat},
\begin{equation}\label{eq:dualinequalities}
 -\Psi_u\geq p,\quad \Psi_{pp}>0,\quad -\Psi_{uu}\Psi_{pp}\geq c\Psi_{up}^2.
\end{equation}
Introduce $x=u/M$, $q=\log p$ and
\begin{equation}\label{eq:normalized}
 \Psi(u,p)=MpL(x,q),\qquad s=-L_x,\qquad D=L_q+L_{qq}.
\end{equation}
Here $x$ is a normalized scalar state variable, not a spatial coordinate in $\Omega$. Direct differentiation gives
\begin{align}
 \Psi_u&=-ps,&\Psi_{uu}&=-\frac pM s_x,&\Psi_{up}&=-(s+s_q),\label{eq:norm1}\\
 \Psi_p&=M(L+L_q),&\Psi_{pp}&=\frac MpD.\label{eq:norm2}
\end{align}
Consequently \eqref{eq:dualinequalities} becomes
\begin{equation}\label{eq:sD}
 s\geq1,\qquad D>0,\qquad s_xD\geq c(s+s_q)^2.
\end{equation}
In particular $s_x\geq0$ and $L$ is concave in $x$.

\begin{lemma}[Bounds in the dual strip]\label{lem:bounds}
Put $d_\beta=1/(M\beta)$. For a sufficiently large $Q>1$, there are constants $C_1,C_2>0$ such that for $q\geq Q$,
\begin{align}
 0&\leq L(x,q)\leq d_\beta q+C_1,\label{eq:Lbound}\\
 0&<L_q(x,q)\leq C_2(1+q),\label{eq:Lqbound}\\
 1&\leq s(x,q)\leq\frac{d_\beta q+C_1}{1-x}\qquad(0\leq x<1).\label{eq:sbound}
\end{align}
The first two bounds hold uniformly for $0\leq x\leq1$.
\end{lemma}
\begin{proof}
Increase $Q$ beyond $\log p_0$, $\log(c_0\beta)$ and $\log\max_u H(u,1)$. Evaluating \eqref{eq:psi} at $v=1$ gives $L\geq0$. The exponential lower bound gives
\[
 \Psi(u,p)\leq\sup_{v\geq0}(pv-c_0e^{\beta v})
 =\frac p{\beta}\big(\log p-\log(c_0\beta)-1\big).
\]
Division by $Mp$ and $1/(M\beta)=d_\beta$ prove \eqref{eq:Lbound}, with $C_1$ chosen positive. From \eqref{eq:psi} and \eqref{eq:norm2}, $ML_q=H(u,V)/p>0$. Convexity in $p$ implies $V=\Psi_p\leq[\Psi(u,2p)-\Psi(u,p)]/p\leq2M L(x,q+\log2)$, where $\Psi(u,p)\geq0$ by the choice of $Q$. Hence $L_q=V/M-L\leq C_2(1+q)$. Finally concavity in $x$ gives $(1-x)s(x,q)\leq L(x,q)-L(1,q)\leq d_\beta q+C_1$. This proves \eqref{eq:sbound}.
\end{proof}

\section{Weighted Riccati inequalities and critical rigidity}\label{sec:rigidity}
For $T>1$ and $q\geq Q$, put
\begin{equation}\label{eq:weights}
 w_0(q;T)=T^{-1}e^{-(q-Q)/T},\qquad
 w_1(q;T)=(q-Q)T^{-2}e^{-(q-Q)/T}.
\end{equation}
Both weights have integral one and their first moments are $Q+T$ and $Q+2T$. They obey
\begin{equation}\label{eq:weightder}
 (w_0)_q=-w_0/T,\quad (w_1)_q=(w_0-w_1)/T,
 \quad T\partial_Tw_0=w_1-w_0.
\end{equation}
Define $S_i(x,T)=\int_Q^\infty s(x,q)w_i(q;T)\,\dd q$, $i=0,1$. These are finite for $x<1$ by \eqref{eq:sbound}, and $S_i\geq1$. The functions are locally absolutely continuous in $x$ on $[0,1)$: for any nonnegative weight here, $s_x\geq0$ and Tonelli's theorem applied to $s(x_2,q)-s(x_1,q)=\int_{x_1}^{x_2}s_x\,\dd x$ proves the assertion and the derivative formula almost everywhere. We do not assume finiteness of $S_i(1,T)$; integration up to $x=1$ follows from Tonelli and $\int_0^1s\,\dd x=L(0,q)-L(1,q)\leq d_\beta q+C_1$.

\begin{lemma}[Exponential averaging and quantitative rigidity]\label{lem:rigidity}
There exist $C>0$ and $T_0>1$ such that
\begin{equation}\label{eq:sandwich}
 \frac1{1-\kappa_Tx}\leq S_0(x,T)\leq\frac1{\kappa_T(1-x)},
 \qquad 0\leq x<1,\quad T\geq T_0,
\end{equation}
where $\kappa_T>0$ and $\kappa_T\to c/d_\beta=cM\beta$. Consequently $\beta\leq\bc$. In the critical case $\beta=\bc$, $0<\kappa_T<1$ for sufficiently large $T$, $1-\kappa_T=O(T^{-1})$, and
\begin{equation}\label{eq:rate0}
 \left|S_0(x,T)-\frac1{1-x}\right|\leq\frac{C}{T(1-x)^2}.
\end{equation}
\end{lemma}
\begin{proof}
For $x<1$ set $N_0=\int(s+s_q)w_0$, $d_0=\int Dw_0$; integrals are over $[Q,\infty)$. Integration by parts on $[Q,R_*]$ followed by $R_*\to\infty$ gives
\begin{align*}
 N_0&=(1+1/T)S_0-s(x,Q)/T,\\
 d_0&=(1+1/T)\int L_qw_0-L_q(x,Q)/T\\
 &\leq (1+1/T)\left(d_\beta+(d_\beta Q+C_1)/T\right)=:b_T.
\end{align*}
The second estimate uses $\int L_qw_0=T^{-1}(\int Lw_0-L(x,Q))$, $L\geq0$ and \eqref{eq:Lbound}. Bounds \eqref{eq:Lbound}--\eqref{eq:sbound} ensure all boundary terms at infinity vanish. As $D>0$, its weighted integral is positive and finite by the displayed identity. By compactness, $s(x,Q)\leq C_3$ on $[0,1]$, choosing $C_3\geq1$. Thus $N_0\geq(1-C_3/T)S_0>0$ for $T>C_3$. Cauchy--Schwarz, first on a finite interval and then by convergence of the improper integrals, gives
\[
 \partial_x S_0\geq c\int\frac{(s+s_q)^2}{D}w_0\geq c\frac{N_0^2}{d_0}\geq\kappa_TS_0^2,
 \qquad \kappa_T=\frac{c(1-C_3/T)^2}{b_T}.
\]
The first inequality holds almost everywhere by Tonelli; the integrals of nonnegative terms may first be treated as extended-valued. The positive quantities $N_0,d_0$ have the stated finite limits, so the finite-interval Cauchy--Schwarz passage is legitimate. For sufficiently large $T$, $\kappa_T>0$ and $\kappa_T\to c/d_\beta$. Integration of $(1/S_0)_x\leq-\kappa_T$ from 0 to $x$ gives $0<1/S_0(x,T)\leq1-\kappa_T x$, since $S_0(0,T)\geq1$. Thus $\kappa_T\leq1$ by $x\uparrow1$, and sending $T\to\infty$ proves $\beta\leq\bc$. It also gives the lower bound in \eqref{eq:sandwich}. Integration from $x$ to $y<1$, dropping $1/S_0(y,T)>0$ and then sending $y\uparrow1$, gives the upper bound. In the critical case $d_\beta=c$, the explicit expression for $\kappa_T$ gives $0<\kappa_T<1$ and $1-\kappa_T=O(T^{-1})$. Subtraction of $1/(1-x)$ from these bounds gives \eqref{eq:rate0}; for example, the lower deficit is $(1-\kappa_T)x/[(1-x)(1-\kappa_Tx)]\leq C/[T(1-x)^2]$.
\end{proof}

\begin{corollary}[Universal obstruction and averaged boundary growth]\label{cor:universal}
Every compatible density with exponential lower bound \eqref{eq:coercivity} satisfies $\beta\leq\bc$; in particular no such density dominates every exponential rate. At $\beta=\bc$, $S_0(x,T)\to(1-x)^{-1}$ locally uniformly for $x<1$, and
\[
 \int_0^1S_0(x,T)\,\dd x\geq\log T-O(1).
\]
\end{corollary}
\begin{proof}
The rate bound and local uniform convergence follow from Lemma~\ref{lem:rigidity}. In the critical case $1-\kappa_T=O(T^{-1})$ and $0<\kappa_T<1$ give $\kappa_T^{-1}\log[1/(1-\kappa_T)]\geq\log T-O(1)$ by integration of the lower bound in \eqref{eq:sandwich}. The averaged integral is finite by Tonelli and the dual growth bound.
\end{proof}
For the critical-envelope arguments below, fix $\beta=\bc$, so $d_\beta=c$.

\begin{lemma}[Quantitative gamma averaging]\label{lem:gamma}
For $T$ sufficiently large and $T(1-x)\geq1$,
\begin{equation}\label{eq:rate1}
 |S_1(x,T)-S_0(x,T)|\leq\frac{C}{\sqrt T(1-x)^{3/2}}.
\end{equation}
The constant is independent of $x$ and $T$ in this region.
\end{lemma}
\begin{proof}
Fix $x<1$ and let $g_x(t)=S_0(x,e^t)$, $T=e^t$, $z=(q-Q)/T$. On any compact $t$-interval the first two $t$-derivatives of $w_0$ are bounded by a constant times a polynomial in $q$ times a decaying exponential; \eqref{eq:sbound} therefore justifies differentiation twice under the integral. From \eqref{eq:weightder},
\[
 g_x'=S_1-S_0,\qquad g_x''=\int s(x,q)(z^2-3z+1)w_0(q;T)\,\dd q.
\]
Since $w_0(q;T)/w_0(q;2T)=2e^{-z/2}$, the absolute value of the polynomial times $w_0(q;T)$ is bounded by $Cw_0(q;2T)$. Thus by \eqref{eq:sandwich}
\begin{equation}\label{eq:gsecond}
 |g_x''(t)|\leq C S_0(x,2T)\leq C/(1-x).
\end{equation}
This bound uses rigidity, not merely the linear growth estimate \eqref{eq:sbound}. The latter alone would produce an estimate growing with $T$. Put $d=1-x$. By \eqref{eq:rate0}, $|g_x(t)-1/d|\leq C/(Td^2)$. Taylor's formula with integral remainder at $t+\eta$, $0<\eta\leq1$, gives
\[
 |g_x'(t)|\leq\frac{C}{\eta Td^2}+\frac{C\eta}{d}.
\]
When $Td\geq1$, choose $\eta=(Td)^{-1/2}$, proving \eqref{eq:rate1}.
\end{proof}

\section{Necessity of the integral criterion}\label{sec:necessity}
The key refinement is to use a mixing coefficient depending on the averaging scale. This produces an integrable error in a differential inequality for the average of the dual remainder $R$.

\begin{lemma}[Transfer of the endpoint envelope]\label{lem:envelope}
Assume also \eqref{eq:upper} with $E$ as in Theorem~\ref{thm:main}. Then with $R(x,q)=L(x,q)-cq$ there are constants $C_3,C_4>0$ such that for all sufficiently large $q$,
\begin{align}
 -\log E(q)-C_3&\leq R(x,q)\leq C_1,\label{eq:Rbounds}\\
 |R(x,q)|&\leq C_4(1+\log q),\label{eq:Rlog}\\
 \Theta(q):=\int_0^1s(x,q)\,\dd x&\leq \log E(q)+C_5.\label{eq:Theta}
\end{align}
\end{lemma}
\begin{proof}
By \eqref{eq:polyE}, $v_q=(q-\KB\log E(q))/\bc$ tends to infinity and $\bc v_q\leq q$. For large $q$ the argument $\bc v_q$ lies in the domain of $E$, so monotonicity and \eqref{eq:upper} give $e^{-q}H(M,v_q)\leq C_0$. Inserting $v_q$ in \eqref{eq:psi} yields
\[
 L(1,q)\geq\frac{v_q-C_0}{M}=cq-\log E(q)-C_0/M.
\]
Since $L_x=-s\leq-1$, $L(x,q)\geq L(1,q)$, giving \eqref{eq:Rbounds} together with \eqref{eq:Lbound}. Equation \eqref{eq:Rlog} follows from \eqref{eq:polyE}. The fundamental theorem of calculus gives $\Theta=L(0,q)-L(1,q)\leq\log E(q)+C_5$. All estimates are uniform in $x$; by increasing $Q$ they hold on the entire dual strip under consideration.
\end{proof}

\subsection{A scale-dependent mixture and the reciprocal inequality}
For $T>1$, define
\begin{equation}\label{eq:mix}
 \varepsilon_T=T^{-1/4},\quad w_T=\varepsilon_Tw_0+(1-\varepsilon_T)w_1,
 \quad S=\varepsilon_TS_0+(1-\varepsilon_T)S_1.
\end{equation}
Here and below, $S=S(x,T)$. We keep $T$ fixed when differentiating with respect to $x$ or integrating by parts in $q$. In particular, no derivative of $\varepsilon_T$ is involved in these operations. The weight $w_T$ is nonnegative and has integral one, and $S\geq1$. Let
\begin{equation}\label{eq:mixedND}
 N_T(x)=\int_Q^\infty(s+s_q)w_T\,\dd q,\qquad
 \mathcal D_T(x)=\int_Q^\infty Dw_T\,\dd q.
\end{equation}
The integrals defining $N_T$ are interpreted initially as limits over finite intervals, while $\mathcal D_T>0$ is an integral of a positive function. The bounds of Lemma~\ref{lem:bounds} and integration by parts ensure these limits are finite for $x<1$. By \eqref{eq:sD}, Tonelli and Cauchy--Schwarz, exactly as in Lemma~\ref{lem:rigidity},
\[
 S_x\geq c\frac{N_T^2}{\mathcal D_T}\quad\text{a.e. on }[0,1).
\]
For any $z\in\R$ and $d>0$,
\[
 \frac{cz^2}{d}-2z+\frac dc=\left(\sqrt{c/d}\,z-\sqrt{d/c}\right)^2\geq0.
\]
Apply this inequality with $z=N_T/S$ and $d=\mathcal D_T$. Since $S\geq1$ and is locally absolutely continuous in $x$, its reciprocal satisfies
\begin{equation}\label{eq:reciprocal}
 \partial_x(1/S)\leq-1+\mathcal E_T(x),\qquad
 \mathcal E_T(x)=\frac{\mathcal D_T(x)-c}{c}-2\left(\frac{N_T(x)}{S(x,T)}-1\right).
\end{equation}
No sign condition on $N_T$ is needed for this square-completion inequality.

\subsection{Quantitative control of the numerator}
By \eqref{eq:weightder}, $w_0(Q;T)=1/T$ and $w_1(Q;T)=0$. Integration by parts gives
\begin{equation}\label{eq:mixN}
 T\left(\frac{N_T}{S}-1\right)
 =1-(1-\varepsilon_T)\frac{S_0}{S}-\varepsilon_T\frac{s(x,Q)}{S}.
\end{equation}
Indeed $\int s_qw_T=-\varepsilon_Ts(x,Q)/T+S/T-(1-\varepsilon_T)S_0/T$. The upper endpoint terms vanish by \eqref{eq:sbound}. We claim that
\begin{equation}\label{eq:Nerror}
 T\int_0^1\left|\frac{N_T}{S}-1\right|\dd x\leq CT^{-1/4}.
\end{equation}
To see this, put $d=1-x$ and split the interval into $I_T=[0,1-T^{-1/2}]$ and $J_T=(1-T^{-1/2},1)$. On $I_T$, $Td\geq T^{1/2}$. The lower estimate \eqref{eq:sandwich} and $1-\kappa_T=O(T^{-1})$ imply
\[
 S_0\geq\frac1{d+C/T}\geq\frac1{2d}
\]
for all sufficiently large $T$. Lemma~\ref{lem:gamma} gives
\[
 |S_1-S_0|\leq C T^{-1/4}/d\leq C T^{-1/4}S_0.
\]
Therefore $|S-S_0|\leq CT^{-1/4}S_0$, so $S\geq S_0/2$ for large $T$ and
\begin{equation}\label{eq:inner}
 |1-S_0/S|\leq CT^{-1/4}\qquad(x\in I_T).
\end{equation}
On $J_T$, the elementary bound $S\geq\varepsilon_TS_0$ gives $0\leq S_0/S\leq T^{1/4}$. Since $|J_T|=T^{-1/2}$,
\[
 \int_{J_T}|1-S_0/S|\,\dd x\leq (1+T^{1/4})T^{-1/2}\leq CT^{-1/4}.
\]
Together with \eqref{eq:inner}, this proves $\int_0^1|1-S_0/S|\,\dd x\leq CT^{-1/4}$. Rewrite \eqref{eq:mixN} as
\[
 T(N_T/S-1)=(1-\varepsilon_T)(1-S_0/S)+\varepsilon_T(1-s(x,Q)/S).
\]
Since $S\geq1$ and $s(x,Q)$ is bounded on $[0,1]$, \eqref{eq:Nerror} follows. The same identity and $S_0/S\leq T^{1/4}$ yield the pointwise estimate
\begin{equation}\label{eq:Nuniform}
 |N_T/S-1|\leq CT^{-3/4}\qquad(0\leq x<1).
\end{equation}

\subsection{The denominator and an averaged remainder}
Recall $R=L-cq$. By Lemmas~\ref{lem:bounds} and \ref{lem:envelope}, uniformly for $0\leq x\leq1$,
\begin{equation}\label{eq:Rderbounds}
 |R(x,q)|\leq C(1+\log q),\qquad |R_q(x,q)|\leq C(1+q),\qquad D=c+R_q+R_{qq}>0.
\end{equation}
For a scalar function $f$ with these growth bounds on $f,f'$, put $f_i(T)=\int_Q^\infty f(q)w_i(q;T)\,\dd q$. The following integration-by-parts identities, whenever the integrals on the left exist as improper integrals, are useful:
\begin{align}
 \int_Q^\infty(f'+f'')w_0\,\dd q
 &=\frac{f_0-f(Q)-f'(Q)}T+\frac{f_0-f(Q)}{T^2},\label{eq:ibp0}\\
 \int_Q^\infty(f'+f'')w_1\,\dd q
 &=\frac{f_1-f_0}T+\frac{f_1-2f_0+f(Q)}{T^2}.\label{eq:ibp1}
\end{align}
For clarity, the first integration by parts gives $\int f'w_0=(f_0-f(Q))/T$ and $\int f'w_1=(f_1-f_0)/T$. Applying it again to $f'$ gives \eqref{eq:ibp0}--\eqref{eq:ibp1}, including the term $f(Q)/T^2$ in the second identity. These calculations are first carried out over $[Q,B]$. Terms involving $f(B),f'(B)$ times either weight or its derivative tend to zero as $B\to\infty$ by their growth bounds. For $f=R(x,\cdot)$, the left integrands equal $(D-c)w_i$; since $D\geq0$, the nonnegative integrals of $Dw_i$ converge to finite limits by these identities. This also avoids assuming a separate pointwise bound on $R_{qq}$.

Let
\begin{equation}\label{eq:r}
 r(q)=\int_0^1 R(x,q)\,\dd x,\qquad r_i(T)=\int_Q^\infty r(q)w_i(q;T)\,\dd q.
\end{equation}
On finite $q$-intervals differentiation of $r$ under the integral is allowed by continuity of the derivatives and compactness of the $x$-interval. The identity $D=c+R_q+R_{qq}$ and positivity of $D$ justify Tonelli when integrating the preceding identities in $x$. We may thus apply \eqref{eq:ibp0}--\eqref{eq:ibp1} to $r$ itself. Moreover,
\begin{equation}\label{eq:rbound}
 r_0(T)\leq C_1,\qquad |r_i(T)|\leq C(1+\log T)\quad(i=0,1).
\end{equation}
The upper bound follows from $R\leq C_1$, and the absolute estimates follow from \eqref{eq:Rderbounds}, the first moments of the weights, and Jensen's inequality for $\log q$. Differentiating in $T$ using \eqref{eq:weightder}, justified locally by exponential domination, gives
\begin{equation}\label{eq:rprime}
 Tr_0'(T)=r_1(T)-r_0(T).
\end{equation}
Combining the two integration-by-parts formulas with the mixture \eqref{eq:mix} yields the exact identity
\begin{align*}
 T\int_0^1(\mathcal D_T-c)\,\dd x
 &=\varepsilon_T[r_0-r(Q)-r'(Q)]\\
 &\quad+(1-\varepsilon_T)(r_1-r_0)\\
 &\quad+T^{-1}\varepsilon_T[r_0-r(Q)]\\
 &\quad+T^{-1}(1-\varepsilon_T)[r_1-2r_0+r(Q)].
\end{align*}
Consequently, by \eqref{eq:rbound},
\begin{equation}\label{eq:Dmean}
 T\int_0^1(\mathcal D_T-c)\,\dd x=r_1-r_0+O(T^{-1/4}\log T).
\end{equation}
Using \eqref{eq:ibp0}--\eqref{eq:ibp1} pointwise with $f=R(x,\cdot)$ instead of $r$, the uniform estimates \eqref{eq:Rderbounds} and boundedness of $R(x,Q),R_q(x,Q)$ on the closed interval give
\begin{equation}\label{eq:Duniform}
 |\mathcal D_T(x)-c|\leq C(1+\log T)/T.
\end{equation}
This estimate holds also at the endpoint for the denominator, although no finite value of $S(1,T)$ is required.

\subsection{An integrated differential inequality}
Set
\begin{equation}\label{eq:B}
 B_T=\int_0^1\mathcal E_T(x)\,\dd x.
\end{equation}
By \eqref{eq:reciprocal}, \eqref{eq:Nerror}, \eqref{eq:Dmean},
\begin{equation}\label{eq:Bmean}
 TB_T=\frac{r_1(T)-r_0(T)}c+O(T^{-1/4}\log T).
\end{equation}
Likewise \eqref{eq:Nuniform}, \eqref{eq:Duniform} give the uniform bound $|\mathcal E_T(x)|\leq CT^{-3/4}$ for large $T$ and $x<1$. Integration of \eqref{eq:reciprocal} from $0$ to $x$, using $S(0,T)\geq1$, gives
\begin{align*}
 1/S(x,T)&\leq 1-x+\int_0^x\mathcal E_T(y)\,\dd y\\
 &=1-x+B_T-\int_x^1\mathcal E_T(y)\,\dd y.
\end{align*}
Hence, for a suitable constant $C>0$,
\begin{equation}\label{eq:recip-final}
 \frac1{S(x,T)}\leq a_T(1-x)+B_T,
 \qquad a_T=1+CT^{-3/4}.
\end{equation}
Positivity of the left-hand side for $x<1$ implies $B_T\geq0$. If $B_T=0$, integration would give $\int_0^1 S\,\dd x\geq a_T^{-1}\int_0^1(1-x)^{-1}\,\dd x=\infty$. This is impossible by \eqref{eq:Theta} and Tonelli, since $\log E(q)=O(1+\log q)$. Thus $B_T>0$ and
\begin{equation}\label{eq:mass-lower}
 \int_0^1 S(x,T)\,\dd x\geq\frac1{a_T}\log\frac{a_T+B_T}{B_T}.
\end{equation}
We next estimate the same integral above. From \eqref{eq:Eass}, for $q\geq T\geq Q$,
\[
 \log E(q)-\log E(T)\leq m\log(q/T).
\]
For $q\leq T$, monotonicity implies that the difference is nonpositive. Consequently
\[
 \log E(q)\leq\log E(T)+m\max\{0,\log(q/T)\}\leq\log E(T)+mq/T.
\]
By the first moment $\int q w_T=Q+(2-\varepsilon_T)T$ and \eqref{eq:Theta}, Tonelli gives
\begin{equation}\label{eq:mass-upper}
 \int_0^1 S(x,T)\,\dd x\leq\int_Q^\infty (\log E(q)+C_5)w_T\,\dd q
 \leq\log E(T)+C_6.
\end{equation}
Combining \eqref{eq:mass-lower} and \eqref{eq:mass-upper}, we obtain
\[
 B_T\geq a_T\exp[-a_T(\log E(T)+C_6)].
\]
Since $a_T-1=O(T^{-3/4})$ and $\log E(T)=O(1+\log T)$, $(a_T-1)\log E(T)\to0$. Therefore there is a constant $C_7>0$ such that
\begin{equation}\label{eq:Bmin}
 B_T\geq C_7/E(T)\qquad(T\text{ sufficiently large}).
\end{equation}
This is the crucial estimate: it retains the full envelope $E$, rather than only its leading polynomial exponent.

Finally, \eqref{eq:rprime}, \eqref{eq:Bmean} and \eqref{eq:Bmin} imply
\begin{equation}\label{eq:final-differential}
 r_0'(T)\geq\frac{cC_7}{E(T)}-C\frac{\log T}{T^{5/4}}.
\end{equation}
The second term is integrable at infinity. Integrate from a fixed sufficiently large $T_0$ to $T$ to obtain
\[
 cC_7\int_{T_0}^T\frac{\dd t}{E(t)}\leq r_0(T)-r_0(T_0)+C\int_{T_0}^\infty\frac{\log t}{t^{5/4}}\,\dd t.
\]
By \eqref{eq:rbound}, the right-hand side is bounded independently of $T$. The integrand on the left is nonnegative, so passage to the limit proves \eqref{eq:integral}, completing the necessity proof of Theorem~\ref{thm:main}.

\begin{remark}
In contrast to a fixed-mixture argument, no special subsequence of $T$ and no subsequent limit of a fixed mixing coefficient are needed. Equation \eqref{eq:final-differential} holds for all sufficiently large $T$. Its error need not be smaller pointwise than $1/E(T)$: integrability of the error is sufficient. The argument uses only $E\geq1$, monotonicity and $h\leq m/q$, not the bound on $h'$.
\end{remark}

\section{Sufficiency: a unified regularized critical profile}\label{sec:construction}
Assume now \eqref{eq:integral}. We build a function $L$ on $[0,1]\times[Q,\infty)$ satisfying \eqref{eq:sD}, then recover a density by inverse partial Legendre transform. All constants in this section refer to the new construction. By monotonicity of $E$,
\begin{equation}\label{eq:Elarge}
 \frac{q}{2E(q)}\leq\int_{q/2}^q\frac{\dd t}{E(t)}\longrightarrow0.
\end{equation}
Thus $E(q)/q\to\infty$, in particular $E(q)\to\infty$. We keep the notation $h=E'/E$ in \eqref{eq:Eass}.

\subsection{Auxiliary functions}
Choose once and for all
\begin{equation}\label{eq:nu}
 0<\nu<\min\{1,1/m\}.
\end{equation}
For $z\geq0$ define
\begin{equation}\label{eq:P}
 b_0(z)=2-(1+z)^{-\nu},\quad P(z)=\frac1{z+b_0(z)},\quad
 F(z)=\int_0^zP(t)\,\dd t.
\end{equation}
These functions are smooth, $1\leq b_0<2$, $b_0'=\nu(1+z)^{-1-\nu}>0$, and $b_0''=-\nu(1+\nu)(1+z)^{-2-\nu}<0$. The regularizer $b_0$ is bounded; this will make the correction error of order $E^{-1}$ rather than a larger power.

\begin{lemma}[Properties of the bounded regularizer]\label{lem:P}
Define $d=b_0'$, $r=-P'/P^2$ and $w=zP$. Then
\begin{align}
 r&=1+d,\qquad 0<d\leq\nu,\qquad 0\leq w<1,\label{eq:rw1}\\
 0&\leq1-rw\leq1-w\leq\frac2{1+z}\leq\frac2\nu(1+z)^\nu d,\label{eq:rw2}\\
 zw'&=w(1-rw),\label{eq:wder}\\
 F(z)&=\log z+C_F+o(1)\quad(z\to\infty),\label{eq:Fasym}
\end{align}
for a finite constant $C_F$. Also $0\leq F(z)\leq\log(1+z)$ for $z\geq0$.
\end{lemma}
\begin{proof}
Differentiation gives $P'=-(1+b_0')P^2$, which proves the formula for $r$. The bounds on $w$ follow from $b_0\geq1$. Concavity gives $b_0(z)-zb_0'(z)\geq b_0(0)=1$, hence $rw=z(1+d)/(z+b_0)\leq1$. Also $r\geq1$, so $1-rw\leq1-w$. Since $1-w=b_0/(z+b_0)\leq2/(1+z)$ and $d=\nu(1+z)^{-1-\nu}$, \eqref{eq:rw2} follows. Differentiating $w=zP$ proves \eqref{eq:wder}. Finally,
\[
 P(z)-\frac1{1+z}=\frac{1-b_0(z)}{(z+b_0(z))(1+z)}=O((1+z)^{-2}).
\]
The difference is integrable on the positive half-line. Integration proves $F(z)-\log(1+z)\to C_F$, equivalent to \eqref{eq:Fasym}. Since $0<P(z)\leq(1+z)^{-1}$, the last assertion follows.
\end{proof}

\subsection{The preliminary profile and a strict diffusion margin}
Set
\begin{equation}\label{eq:L0}
 z=(1-x)E(q),\qquad L_0(x,q)=cq-\log E(q)+F(z),\quad s_0=-(L_0)_x.
\end{equation}
For $x=1$, the profile is finite and equals $cq-\log E(q)$. For each fixed $x<1$, \eqref{eq:Fasym} implies $L_0=cq+\log(1-x)+C_F+o(1)$, the singular critical profile in the interior.

Because $z_x=-E$, $z_q=hz$ and $zP'/P=-rw$, direct differentiation gives
\begin{align}
 s_0&=EP(z),\qquad (s_0)_x=rs_0^2,\label{eq:s0x}\\
 s_0+(s_0)_q&=s_0[1+h(1-rw)],\label{eq:s0q}\\
 (L_0)_q&=c-h(1-w),\label{eq:L0q}\\
 (L_0)_{qq}&=-h'(1-w)+h^2 w(1-rw),\label{eq:L0qq}\\
 D_0&:=(L_0)_q+(L_0)_{qq}=c-(h+h')(1-w)+h^2w(1-rw).\label{eq:D0}
\end{align}
In the last two lines we used \eqref{eq:wder}. All quantities $r,d,w$ are evaluated at $z$.

\begin{proposition}[Strict compatibility of the preliminary diffusion part]\label{prop:preliminary}
For $Q$ sufficiently large and all $0\leq x\leq1$, $q\geq Q$, we have $D_0>0$ and
\begin{equation}\label{eq:margin}
 (s_0)_xD_0>c(s_0+(s_0)_q)^2.
\end{equation}
Moreover $D_0=O(1)$ uniformly in $x$.
\end{proposition}
\begin{proof}
By \eqref{eq:D0}, \eqref{eq:rw2} and $h\geq0$, we have $D_0\geq c-(h+|h'|)(1-w)$. Since $h+|h'|=O(q^{-1})$, $D_0>c/2$ for large $q$, and the same formulas give $D_0=O(1)$. Expanding and using $r=1+d$,
\begin{align*}
 rD_0-c[1+h(1-rw)]^2
 &\geq cd-(1+d)(h+|h'|)(1-w)\\
 &\qquad-2ch(1-rw)-ch^2(1-rw)^2\\
 &\geq cd-C(h+|h'|+h^2)(1-w)\\
 &\geq d[c-C(h+|h'|+h^2)(1+z)^\nu].
\end{align*}
The last step uses \eqref{eq:rw2}; all constants are independent of $x$. By \eqref{eq:Eass}, \eqref{eq:polyE} and $0\leq z\leq E(q)$,
\[
 (h+|h'|+h^2)(1+z)^\nu\leq C q^{m\nu-1}\longrightarrow0
\]
by \eqref{eq:nu}. Thus the last square bracket is at least $c/2$ for large $q$, and $d>0$ at every finite $z$. The strict inequality \eqref{eq:margin} now follows from \eqref{eq:s0x}--\eqref{eq:s0q}.
\end{proof}

\subsection{Enforcing the reaction inequality}
The profile $L_0$ has the desired diffusion inequality, but not yet $s_0\geq1$: indeed $s_0(0,q)=E/(E+b_0(E))<1$. Define
\begin{equation}\label{eq:eta}
 \delta(q)=\frac{b_0(E(q))}{E(q)},\qquad \eta(q)=1+\delta(q),\qquad s=\eta s_0.
\end{equation}
Then $s(0,q)=1$, and $s_x=\eta(s_0)_x>0$, so $s\geq1$ everywhere. To realize this as the negative $x$ derivative of a potential, set
\begin{equation}\label{eq:W}
 W(x,q)=F(z)-F(E(q)),\qquad
 L(x,q)=L_0(x,q)+\delta(q)W(x,q)+J(q),
\end{equation}
where $J$ depends only on $q$ and will be specified below. Direct differentiation gives $-L_x=\eta s_0=s$, as required.

\begin{lemma}[Uniform estimates for the normalization]\label{lem:normalization}
As $q\to\infty$,
\begin{align}
 &\delta>0,\quad \delta'\leq0,\quad
 \delta=O(E^{-1}),\quad \delta'=O(q^{-1}E^{-1}),\quad \delta''=O(q^{-2}E^{-1}),\label{eq:deltabounds}\\
 &W\leq0,\quad |W|\leq C(1+\log q),\quad
 W_q=O(q^{-1}),\quad W_{qq}=O(q^{-2}),\label{eq:Wbounds}
\end{align}
with the $W$ estimates uniform for $0\leq x\leq1$.
\end{lemma}
\begin{proof}
The first bound for $\delta$ follows from $1\leq b_0<2$. Write $B(E)=Eb_0'(E)-b_0(E)$. Then
\[
 \delta'=\frac hE B(E),\qquad \delta''=\frac{h'-h^2}{E}B(E)+h^2E b_0''(E).
\]
Concavity gives $B(E)\leq-b_0(0)<0$. Since $h\geq0$, $\delta'\leq0$. The explicit formulas for $b_0',b_0''$ show $B(E)=O(1)$ and $E^2 b_0''(E)=O(1)$ for $E\geq1$. Thus the estimates on $h,h'$ in \eqref{eq:Eass} yield \eqref{eq:deltabounds}. Since $0\leq z\leq E$, $-F(E)\leq W\leq0$, and the bound on $F$ in Lemma~\ref{lem:P} gives $|W|\leq C(1+\log E)\leq C(1+\log q)$. Differentiation yields
\begin{align*}
 W_q&=h[w(z)-w(E)],\\
 W_{qq}&=h'[w(z)-w(E)]\\
 &\quad+h^2\{w(z)[1-r(z)w(z)]-w(E)[1-r(E)w(E)]\}.
\end{align*}
The bounded quantities in braces, together with \eqref{eq:Eass}, give \eqref{eq:Wbounds}.
\end{proof}

\subsection{The tail-integral correction}
The remaining task is to preserve the diffusion margin after multiplying $s_0$ by $\eta$. Put $D=L_q+L_{qq}$. By \eqref{eq:W},
\begin{align}
 D-\eta D_0={}&(\delta'+\delta'')W+(\delta+2\delta')W_q
                 +\delta W_{qq}-\delta D_0+J'+J''.\label{eq:Dcorr}
\end{align}
Proposition~\ref{prop:preliminary} and Lemma~\ref{lem:normalization} give a constant $C_{\rm corr}>0$, independent of $J$, such that
\begin{equation}\label{eq:Derror}
 D-\eta D_0\geq J'+J''-\frac{C_{\rm corr}}{E(q)}.
\end{equation}
Indeed the first correction term in \eqref{eq:Dcorr} has absolute value bounded by $C(1+\log q)/(qE)$, the next two by $C/(qE)$ and $C/(q^2E)$, and the fourth by $C/E$. Thus their sum is $O(E^{-1})$, uniformly in $x$. Keeping the factor $q^{-1}$ in $\delta'$ is essential for this estimate; replacing the first bound by $O((1+\log q)/E)$ would lose the sharp logarithmic cases.

Choose a constant $K>2C_{\rm corr}$ and define
\begin{equation}\label{eq:J}
 J(q)=-K\int_q^\infty\frac{\dd t}{E(t)}.
\end{equation}
This is finite by \eqref{eq:integral}, negative, and tends to zero. Its derivatives are
\begin{equation}\label{eq:Jder}
 J'=K/E,\qquad J''=-Kh/E,\qquad J'+J''=\frac K E(1-h).
\end{equation}
For sufficiently large $q$ we have $h\leq1/2$; hence $J'+J''\geq K/(2E)>C_{\rm corr}/E$. Equations \eqref{eq:Derror} and \eqref{eq:margin} give
\begin{equation}\label{eq:Dpositive}
 D\geq\eta D_0>0.
\end{equation}
Note that the condition ensuring the existence of $J$ is exactly the condition already found in the necessity proof.

\begin{proposition}[Final dual compatibility and growth]\label{prop:finalL}
For sufficiently large $Q$, the function $L$ defined by \eqref{eq:L0}, \eqref{eq:eta}, \eqref{eq:W} and \eqref{eq:J} is $C^2$ on $[0,1]\times[Q,\infty)$ and satisfies
\begin{equation}\label{eq:fullsD}
 s=-L_x\geq1,\qquad D>0,\qquad s_xD>c(s+s_q)^2.
\end{equation}
Moreover, uniformly in $x\in[0,1]$,
\begin{align}
 L(x,q)&\leq cq+C,\label{eq:Lfinal-upper}\\
 L(x,q)&\geq cq-\log E(q)-o(1),\label{eq:Lfinal-lower}\\
 L_q(x,q)&=c+o(1).\label{eq:Lfinal-q}
\end{align}
At the endpoint and on compact interior intervals, respectively,
\begin{align}
 L(1,q)&=cq-\log E(q)+o(1),\label{eq:Lfinal-end}\\
 L(x,q)&=cq+\log(1-x)+C_F+o(1)\quad(0\leq x<1).\label{eq:Lfinal-int}
\end{align}
\end{proposition}
\begin{proof}
We have already shown $s\geq1$ and \eqref{eq:Dpositive}. Also
\[
 s_x=\eta(s_0)_x,\qquad s+s_q=\eta(s_0+(s_0)_q)+\eta's_0.
\]
By \eqref{eq:deltabounds}, $\eta'\leq0$ and $\eta'/\eta\to0$. From \eqref{eq:s0q}, the bracket $1+h(1-rw)+\eta'/\eta$ is at least $1/2$ for large $q$. Therefore
\[
 0<s+s_q\leq\eta(s_0+(s_0)_q).
\]
In particular this inequality may be squared. By \eqref{eq:margin} and \eqref{eq:Dpositive},
\[
 s_xD\geq\eta^2(s_0)_xD_0>c\eta^2(s_0+(s_0)_q)^2\geq c(s+s_q)^2.
\]
This proves \eqref{eq:fullsD}. The functions defining $L$ are $C^2$ under the assumptions on $E$ (and smooth if $E$ is smooth); the formulas for $F$ are smooth through $z=0$ by local extension.

Since $\delta>0$, $W\leq0$ and $J<0$, $L\leq L_0$. From $F(z)\leq F(E)\leq\log E+C$, \eqref{eq:Lfinal-upper} follows. Conversely $F(z)\geq0$, $|\delta W|\leq C(1+\log E)/E=o(1)$, and $J=o(1)$, proving \eqref{eq:Lfinal-lower}. Differentiation of \eqref{eq:W} yields $L_q=c-h(1-w)+\delta'W+\delta W_q+J'$, so \eqref{eq:Lfinal-q} follows from the estimates just proved and $E\to\infty$. At $x=1$, $F(0)=0$ and $W=-F(E)$, giving \eqref{eq:Lfinal-end}. If $x$ belongs to a compact subset of $[0,1)$, then $z=(1-x)E\to\infty$ uniformly there. The asymptotic expansion \eqref{eq:Fasym} gives \eqref{eq:Lfinal-int}, uniformly on such subsets.
\end{proof}

\section{Inverse transform and sharp asymptotics}\label{sec:inverse}
We now prove that the constructed dual profile gives a density on the entire physical strip, not just on its interior or on a large-$v$ substrip.

\begin{lemma}[Inverse partial Legendre transform]\label{lem:inverse}
Suppose $L\in C^2([0,1]\times[Q,\infty))$ satisfies \eqref{eq:fullsD} and \eqref{eq:Lfinal-upper}, and $L+L_q\to\infty$ uniformly in $x$. Then there is a constant $v_*>0$ such that
\begin{equation}\label{eq:inverse}
 \Psi(u,p)=MpL(u/M,\log p),\quad p_0=e^Q,\qquad
 H(u,v)=\sup_{p\geq p_0}\{p(v+v_*)-\Psi(u,p)\}
\end{equation}
defines a compatible $C^2$ density on $\RM$, with $H_u\geq H_v>0$, positive definite $\AH$ and \eqref{eq:lower}. Its value is
\begin{equation}\label{eq:Hvalue}
 H(u,v)=Me^qL_q(x,q),\qquad v+v_*=M[L(x,q)+L_q(x,q)],\quad x=u/M,
\end{equation}
where the second equation determines a unique $q>Q$.
\end{lemma}
\begin{proof}
Equations \eqref{eq:norm1}--\eqref{eq:norm2} apply to the definition of $\Psi$ in \eqref{eq:inverse}. In particular, $\Psi_{pp}=MD/p>0$ and $\Psi_p=M(L+L_q)\to\infty$. Choose $v_*>\max\{0,\max_{0\leq u\leq M}\Psi_p(u,p_0)\}$. For every finite $(u,v)\in\RM$, strict monotonicity and divergence of $\Psi_p(u,p)$ imply that $\Psi_p(u,p)=v+v_*$ has a unique solution $p>p_0$. The function maximized in \eqref{eq:inverse} has positive derivative at $p_0$, negative derivative for sufficiently large $p$, and strictly decreasing derivative everywhere. Thus its unique global maximum is attained at this solution. The implicit function theorem gives $p\in C^1$ locally, and differentiation of the maximal value gives
\begin{align}
 H_v&=p,& H_u&=-\Psi_u,& H_{vv}&=\frac1{\Psi_{pp}},\label{eq:invder1}\\
 H_{uv}&=-\frac{\Psi_{up}}{\Psi_{pp}},& H_{uu}&=-\Psi_{uu}+\frac{\Psi_{up}^2}{\Psi_{pp}}.\label{eq:invder2}
\end{align}
At any finite boundary point, extend the dual function locally as a $C^2$ function across the boundary in $u$, and use the same implicit equation near its interior solution $p>p_0$. Positivity of $\Psi_{pp}$ persists locally. This proves $C^2$ regularity up to the closed boundary, including the corners with $v=0$. For the explicit construction the extension follows directly from the formula for $F$, which is smooth in a neighborhood of $z=0$, and the remaining operations in \eqref{eq:W}. The same reasoning gives $C^\infty$ regularity when $E$ is smooth. No global extension preserving compatibility is required.

By \eqref{eq:fullsD}, $-\Psi_u=ps\geq p$, and
\[
 H_{uu}H_{vv}-AH_{uv}^2
 =\frac{-\Psi_{uu}\Psi_{pp}-c\Psi_{up}^2}{\Psi_{pp}^2}>0.
\]
Since $H_{vv}>0$, this also gives $H_{uu}>0$ and positive definiteness of $\AH$. Compatibility follows. To prove the critical lower bound, use $\Psi(u,p)\leq Mcp\log p+MCp=\bc^{-1}p\log p+MCp$. Therefore
\[
 H(u,v)\geq\sup_{p\geq p_0}\{p(v+v_*-MC)-\bc^{-1}p\log p\}.
\]
The unconstrained maximizer of the right-hand expression is $p_*=\exp[\bc(v+v_*-MC)-1]$. Increasing $v_*$ if needed ensures $p_*\geq p_0$ for all $v\geq0$; the lower bound is then $\bc^{-1}p_*=c_0e^{\bc v}$ with a constant $c_0>0$. Finally substitute $\Psi_p=M(L+L_q)=v+v_*$ at the maximizer into \eqref{eq:inverse} to obtain \eqref{eq:Hvalue}.
\end{proof}

By Proposition~\ref{prop:finalL}, $L+L_q\to\infty$ uniformly because $L\geq cq-O(\log q)$ and $L_q\to c$. Thus Lemma~\ref{lem:inverse} applies to the explicit construction. This already proves critical coercivity, but the endpoint upper bound requires precise control of the inverse relation.

\begin{proposition}[Asymptotic transfer at the endpoint and in the interior]\label{prop:asymptotics}
For the constructed density $H$,
\begin{align}
 H(M,v)&\sim C_M e^{\bc v}E(\bc v)^{\KB},\label{eq:CM}\\
 H(u,v)&\sim C_{\rm int}(1-u/M)^{-\KB}e^{\bc v}\label{eq:CI}
\end{align}
with $C_M=\bc^{-1}e^{\bc v_*-1}$, $C_{\rm int}=C_Me^{-\KB C_F}$ and locally uniform convergence in $0\leq u<M$.
\end{proposition}
\begin{proof}
As $v\to\infty$, the solution $q$ of \eqref{eq:Hvalue} tends to infinity, uniformly in $x$. Indeed $M(L+L_q)$ is continuous and bounded on each compact dual rectangle, whereas $v+v_*\to\infty$. At $x=1$, \eqref{eq:Lfinal-end} and \eqref{eq:Lfinal-q} give
\begin{align*}
 v+v_*&=M[cq-\log E(q)+c+o(1)],\\
 q&=\bc(v+v_*)+\KB\log E(q)-1+o(1).
\end{align*}
Since $\log E(q)=O(1+\log q)$, the second equality first yields $q\sim\bc v$, and then $q-\bc v=O(\log v)$. The logarithmic derivative bound on $E$ gives, when both arguments are in its domain,
\begin{equation}\label{eq:Etransfer}
 |\log E(q)-\log E(\bc v)|\leq m\left|\log\frac{q}{\bc v}\right|\longrightarrow0.
\end{equation}
Consequently $E(q)/E(\bc v)\to1$. Exponentiation of the equation for $q$ gives
\[
 e^q\sim e^{\bc v_*-1}e^{\bc v}E(\bc v)^{\KB}.
\]
Together with $H(M,v)=Me^qL_q(1,q)$ and $ML_q(1,q)\to Mc=1/\bc$, this proves \eqref{eq:CM} and the asserted value of $C_M$.

For $0\leq x<1$, the expansion \eqref{eq:Lfinal-int} instead gives
\[
 \bc(v+v_*)=q+\KB\log(1-x)+\KB C_F+1+o(1).
\]
The errors are uniform on compact subsets of $[0,1)$ by Proposition~\ref{prop:finalL} and uniform divergence of $q$ there. Thus $e^q\sim e^{\bc(v+v_*)-1}(1-x)^{-\KB}e^{-\KB C_F}$, uniformly on each such compact subset. Substituting in \eqref{eq:Hvalue} proves \eqref{eq:CI}.
\end{proof}

Equation \eqref{eq:CM} yields the required endpoint upper bound \eqref{eq:upper} for all sufficiently large $v$. If a bound on the entire strip is desired, extend the positive envelope arbitrarily and continuously to smaller $v$ and increase its multiplicative constant. Moreover $H_u\geq H_v>0$ in the construction, so its endpoint upper bound also controls $H(u,v)$ for $0\leq u\leq M$. By \eqref{eq:Elarge}, $E(\bc v)\to\infty$; hence
\[
 \frac{H(M,v)}{H(0,v)}\sim e^{\KB C_F}E(\bc v)^{\KB}\longrightarrow\infty.
\]
For a multiplicatively separable positive density this ratio would be constant. Thus the constructed density is nonseparable. This completes the sufficiency and all additional assertions of Theorem~\ref{thm:main}.

\section{Extension to nondecreasing doubling envelopes}\label{sec:doubling}
\begin{theorem}[Integral criterion without smoothness]\label{thm:doubling}
Let $E:[Q_0,\infty)\to[1,\infty)$ be nondecreasing and satisfy $E(2q)\leq C_D E(q)$ on this tail for a finite constant $C_D\geq1$. No continuity or differentiability is assumed. A compatible density satisfying \eqref{eq:lower}--\eqref{eq:upper} exists if and only if \eqref{eq:integral} holds. When it holds, the density can be chosen $C^\infty$ up to the finite boundary, with $H_u\geq H_v>0$ and positive definite diffusion matrix. Moreover $H(M,v)$ is comparable from both sides to $e^{\bc v}E(\bc v)^{\KB}$ for all sufficiently large $v$, and \eqref{eq:int-asymp} holds. Equivalence with a single asymptotic constant at the endpoint is not asserted for arbitrary discontinuous $E$.
\end{theorem}
\begin{proof}
Put $g(t)=\log E(e^t)$, $a_0=\log2$. Then $g$ is locally bounded, nondecreasing and $0\leq g(t+a_0)-g(t)\leq\log C_D$. Choose a nonnegative smooth compactly supported function $\chi$ on $(0,a_0)$ with integral one. On $t>\log Q_0+a_0$ set $\widetilde g(t)=\int_0^{a_0}\chi(s)g(t-s)\,\dd s$. This convolution is smooth and nondecreasing. Monotonicity gives $g(t)-\log C_D\leq\widetilde g(t)\leq g(t)$. For $j\geq1$, differentiating the convolution in the kernel and using its zero derivative integral gives
\[
 \widetilde g^{(j)}(t)=\int_0^{a_0}\chi^{(j)}(s)[g(t-s)-g(t)]\,\dd s,
 \qquad |\widetilde g^{(j)}(t)|\leq\log C_D\|\chi^{(j)}\|_1.
\]
Hence $\widetilde E(q)=\exp(\widetilde g(\log q))$ satisfies $E/C_D\leq\widetilde E\leq E$ on the tail and $\widetilde E\geq1$. Its logarithmic derivative is $\widetilde g'(\log q)/q\geq0$, and the derivative of that expression is $(\widetilde g''-\widetilde g')(\log q)/q^2$. Thus \eqref{eq:Eass} holds for $\widetilde E$. The two reciprocal integrals converge or diverge together. If the integral converges, Theorem~\ref{thm:main} constructs a smooth density with the exact endpoint asymptotics for $\widetilde E$; comparability gives the asserted bounds for $E$ and the same interior asymptotics. Conversely, any admissible upper bound for $E$ implies one for $\widetilde E$ after increasing the constant by $C_D^{\KB}$, so necessity in Theorem~\ref{thm:main} applies.
\end{proof}
The differentiable hypotheses \eqref{eq:Eass} imply doubling by integrating $E'/E\leq m/q$ over $[q,2q]$. Thus the preceding theorem is a genuine extension of the existence criterion, whereas the precise asymptotic equivalence is retained under the differentiable hypotheses.
\section{Consequences and equivalent formulations}\label{sec:applications}
The main result may be expressed directly in terms of an endpoint correction factor in the original variables.
\begin{corollary}[Criterion in the physical variable]\label{cor:G}
Let $G$ be positive and $C^2$ for all sufficiently large $v$, eventually nondecreasing, and suppose
\[
 (\log G)'=O(v^{-1}),\qquad (\log G)''=O(v^{-2}).
\]
There is a compatible density with \eqref{eq:lower} and $H(M,v)\leq C G(v)e^{\bc v}$ for all sufficiently large $v$ if and only if
\begin{equation}\label{eq:Gcriterion}
 \int^\infty G(v)^{-1/\KB}\,\dd v
 =\int^\infty G(v)^{-\frac{(a-b)^2}{4ab}}\,\dd v<\infty.
\end{equation}
If the integral converges, the density can be chosen with $H(M,v)\sim C_*G(v)e^{\bc v}$.
\end{corollary}
\begin{proof}
Put $E(q)=G(q/\bc)^{1/\KB}$ for $q$ sufficiently large. Multiply $E$ by a fixed positive constant if necessary so that $E\geq1$; this is possible since $G$ is positive and eventually nondecreasing. Such a multiplication changes neither convergence nor the class of upper bounds up to a constant. The chain rule and the assumptions on $G$ give \eqref{eq:Eass}. Substitution $q=\bc v$ in the integral and Theorem~\ref{thm:main} establish the result, including the asymptotics.
\end{proof}

\begin{remark}
If $G$ is positive, eventually nondecreasing and doubling, the same integral criterion \eqref{eq:Gcriterion} holds by Theorem~\ref{thm:doubling}, applied to $E(q)=G(q/\bc)^{1/\KB}$ after a harmless constant rescaling. The endpoint asymptotic equivalence is then replaced by two-sided comparability for the constructed smooth density.
\end{remark}
\subsection{Polynomial and logarithmic corrections}
For a real exponent $k$, the upper bound $H(M,v)\leq C(1+v)^ke^{\bc v}$ at the critical rate is attainable exactly when $k>\KB$. For $k\geq0$ this follows from $E(q)=q^{k/\KB}$ on $q\geq Q>1$, since $\int^\infty q^{-k/\KB}\,\dd q$ converges precisely in that range. If $k<0$, the bound implies the unattainable estimate with $k=0$. The use of $1+v$ rather than $v$ has no effect on this large-$v$ statement and permits a continuous positive envelope at $v=0$. The construction attains the exact asymptotic $C v^ke^{\bc v}$. Thus no separate polynomial obstruction or construction is needed.

\begin{corollary}[Sharp first logarithmic correction]\label{cor:log}
For $\gamma\in\R$, there exists a compatible density satisfying \eqref{eq:lower} and
\begin{equation}\label{eq:logbound}
 H(M,v)\leq C(1+v)^{\KB}[\log(2+v)]^\gamma e^{\bc v}\qquad(v\geq0)
\end{equation}
if and only if $\gamma>\KB$. In that case it can be chosen smooth, with the asymptotic behavior
\[ H(M,v)\sim C_*v^{\KB}(\log v)^\gamma e^{\bc v}. \]
\end{corollary}
\begin{proof}
Take $E(q)=q(\log q)^g$, with $g=\gamma/\KB$, for sufficiently large $Q$. For every fixed real $g$, $E$ is positive, eventually increasing and tends to infinity. Moreover $h=1/q+g/(q\log q)$ is nonnegative for large $q$, $h=O(q^{-1})$ and $h'=O(q^{-2})$. Hence \eqref{eq:Eass} holds on a suitable tail. The integral $\int^\infty [q(\log q)^g]^{-1}\,\dd q$ converges exactly for $g>1$, by $t=\log q$. Theorem~\ref{thm:main} proves the equivalence. Replacing $q$ by $\bc v$ changes the envelope by a constant asymptotically, and increasing the bound's constant on bounded intervals gives \eqref{eq:logbound} for every $v\geq0$.
\end{proof}
In particular any critical compatible density satisfies
\begin{equation}\label{eq:limsup}
 \limsup_{v\to\infty}\frac{H(M,v)}{v^{\KB}(\log v)^{\KB}e^{\bc v}}=+\infty.
\end{equation}
Indeed a finite limsup of this positive ratio would yield the forbidden upper bound at $\gamma=\KB$ on a tail. This assertion is a limsup statement, not a uniform pointwise lower bound of the displayed order.

\subsection{Arbitrary finite sequences of iterated logarithms}
For sufficiently large $q$, define $\log_1 q=\log q$ and $\log_{j+1}q=\log(\log_j q)$. All logarithms below are taken on tails where their values are positive. For any fixed positive integer $n$ and real $\theta$, put
\begin{equation}\label{eq:iterE}
 E_n(q)=q\left(\prod_{j=1}^{n-1}\log_j q\right)(\log_n q)^\theta.
\end{equation}
The empty product when $n=1$ is one. Each $E_n$ is eventually increasing and $E_n\to\infty$. To check \eqref{eq:Eass}, note that
\[
 (\log E_n)'=\frac1q+\sum_{j=1}^{n-1}\frac1{q\prod_{i=1}^j\log_i q}
 +\frac{\theta}{q\prod_{i=1}^n\log_i q}.
\]
The first term dominates any negative contribution from the last term, and the derivative is $O(q^{-1})$. Differentiating any summand produces a term of order at most $q^{-2}$, because each iterated logarithm is at least one eventually and has logarithmic derivative bounded by $1/q$. Thus the second derivative is $O(q^{-2})$. The substitution $t=\log_n q$ gives exactly
\[
 \int^\infty\frac{\dd q}{E_n(q)}=\int^\infty\frac{\dd t}{t^\theta}.
\]
We deduce the following consequence.
\begin{corollary}[Iterated logarithmic hierarchy]\label{cor:iter}
For each integer $n\geq1$ and $\gamma\in\R$, a compatible density satisfying \eqref{eq:lower} and
\begin{equation}\label{eq:iterbound}
 H(M,v)\leq C e^{\bc v}v^{\KB}
 \left(\prod_{j=1}^{n-1}(\log_j v)^{\KB}\right)(\log_n v)^\gamma
\end{equation}
for all sufficiently large $v$ exists if and only if $\gamma>\KB$. In the admissible range the constructed smooth density is asymptotically equivalent to the right-hand side, with an appropriate positive multiplicative constant.
\end{corollary}
\begin{proof}
Use \eqref{eq:iterE} with $\theta=\gamma/\KB$ and Theorem~\ref{thm:main}. Each $\log_j(\bc v)/\log_j v\to1$, so the stated envelope is asymptotically proportional to $E_n(\bc v)^{\KB}$. The integral test above is equivalent to $\gamma>\KB$.
\end{proof}

\subsection{Other growth envelopes}
The integral test also applies to corrections not expressible as a finite product of iterated logarithmic powers. For instance, if $0<\alpha<1$ and $E(q)=q\exp((\log q)^\alpha)$, then $h=1/q+\alpha(\log q)^{\alpha-1}/q$ and $h'=O(q^{-2})$, and $\int^\infty E^{-1}\,\dd q=\int^\infty e^{-t^\alpha}\,\dd t<\infty$ by $t=\log q$. The endpoint envelope is therefore attainable, with precise growth proportional to $v^{\KB}\exp(\KB(\log(\bc v))^\alpha)e^{\bc v}$; one may replace $\log(\bc v)$ by $\log v$ in this equivalence since $\alpha<1$.

\begin{table}[htbp]
\centering
\caption{Illustrative tail envelopes and the exact integral test. All formulas are for sufficiently large $q$.}
\label{tab:examples}
\begin{tabular}{@{}lll@{}}
\toprule
$E(q)$ & $\int^\infty E^{-1}$ converges when & Attainability\\
\midrule
$q^\rho$ ($\rho\geq0$) & $\rho>1$ & iff $\rho>1$\\
$q(\log q)^g$ & $g>1$ & iff $g>1$\\
$q\log q(\log_2 q)^\theta$ & $\theta>1$ & iff $\theta>1$\\
$q\log q\log_2 q(\log_3 q)^\theta$ & $\theta>1$ & iff $\theta>1$\\
$q\exp((\log q)^\alpha)$ & $0<\alpha<1$ (range considered) & yes in this range\\
\bottomrule
\end{tabular}
\end{table}

\begin{corollary}[Attainment and complete exponential classification]\label{cor:attainment}
Let $\mathcal E_{\rm gen}$ be the set of positive rates $\beta$ for which a compatible density satisfying \eqref{eq:coercivity} exists, $\mathcal E_{\rm sep}$ its restriction to positive product densities, and $\mathcal E_{\rm comp}$ its restriction to densities with the additional uniform upper bound $H(u,v)\leq C_0e^{\beta v}$. Then
\[
 \mathcal E_{\rm gen}=(0,\bc],\qquad
 \mathcal E_{\rm sep}=\mathcal E_{\rm comp}=(0,\bc).
\]
Even an upper bound $H(M,v)\leq C_0e^{\bc v}$ only at the endpoint is impossible at the critical rate.
\end{corollary}
\begin{proof}
Corollary~\ref{cor:universal} rules out rates above $\bc$ and Theorem~\ref{thm:exponential} provides every subcritical rate, with two-sided uniform exponential bounds. At equality take $E(q)=q^2$ in Theorem~\ref{thm:main}; it satisfies the assumptions and its reciprocal is integrable. Proposition~\ref{prop:product} excludes equality for product densities. With $E=1$, Theorem~\ref{thm:main} excludes the endpoint exponential upper bound and therefore also uniform two-sided bounds.
\end{proof}
\section{Consequences and scope for global existence}
\label{sec:application}
For completeness we record how exponential coercivity enters the usual continuation argument, in order to distinguish precisely the optimality of the density construction from a sufficient global existence result. This section concerns a standard smoothing application of the preceding estimates. Critical attainment allows equality in the one-dimensional version of this argument, without implying a sharp PDE threshold.

\begin{corollary}[A sufficient exponential-growth condition]\label{cor:global}
Assume \eqref{eq:fassumptions}, let $a\ne b$, and suppose that for some constants $C_f>0$ and $\alpha>0$,
\begin{equation}\label{eq:f-growth}
 f(u,v)\leq C_f e^{\alpha v}\qquad(0\leq u\leq M,\ v\geq0).
\end{equation}
If
\begin{equation}\label{eq:global-threshold}
 \begin{cases}\alpha M\leq\KB,&N=1,\\ \alpha M<2\KB/N,&N\geq2.\end{cases},
\end{equation}
then every admissible solution is global and uniformly bounded in time. For $N\geq2$ this sufficient condition is $\alpha M<8ab/[N(a-b)^2]$.
\end{corollary}
\begin{proof}
Choose a finite $p\geq1$, $p>N/2$, with $\beta=\alpha p\leq\bc$. If $N=1$ one may use $p=1$ even at equality. Otherwise the strict condition permits $\beta<\bc$. Choose a compatible density with $H\geq c_0 e^{\beta v}$ from Corollary~\ref{cor:attainment}. These inequalities hold independently of the zero set of $f$. Therefore monotonicity gives
\[
 c_0\int_\Omega e^{\alpha p v(t,x)}\,dx\leq\LH(t)\leq\LH(0).
\]
The right-hand side is finite by boundedness of the initial data. Consequently
\begin{equation}\label{eq:uniform-source}
 \norm{f(u(t),v(t))}_{L^p(\Omega)}^p\leq C_f^p\LH(0)/c_0
 \qquad(0\leq t<T_{\max}).
\end{equation}
Write $S_b(t)$ for the Neumann heat semigroup generated by $b\Delta$. Its usual short-time smoothing estimate on a bounded smooth domain is
\[
 \norm{S_b(\tau)w}_{L^\infty}\leq C(1+\tau^{-N/(2p)})\norm{w}_{L^p}
 \qquad(0<\tau\leq1).
\]
Using Duhamel's formula on $[0,t]$ when $0<t\leq1$, the $L^\infty$ contraction and \eqref{eq:uniform-source} yield a bound independent of $t$, because $N/(2p)<1$. For $1\leq t<T_{\max}$, use the same formula on the interval $[t-1,t]$:
\[
 v(t)=S_b(1)v(t-1)+\int_{t-1}^t S_b(t-s)f(u(s),v(s))\,ds.
\]
The first term is bounded uniformly in $L^\infty$ by $L^1$--$L^\infty$ smoothing at time one and the mass estimate \eqref{eq:mass}. The second term is uniformly bounded by \eqref{eq:uniform-source} and
\[
 \int_0^1(1+\tau^{-N/(2p)})\,d\tau<\infty.
\]
Thus $\sup_{0\leq t<T_{\max}}\norm{v(t)}_{L^\infty}<\infty$. Together with $0\leq u\leq M$, the classical continuation criterion gives $T_{\max}=\infty$ and the same estimates provide uniform-in-time boundedness.
\end{proof}

\begin{remark}
The use of unit-length time intervals in this proof is important for a uniform-in-time conclusion under Neumann boundary conditions. The Neumann heat semigroup preserves constants; a decay estimate proportional to $t^{-N/(2p)}$ alone cannot be applied uniformly for all large times. The mass bound controls the starting term on each time interval. The condition \eqref{eq:global-threshold} is a sufficient condition for global existence obtained from these densities and the smoothing argument, and is not claimed to be necessary. For equal diffusion coefficients, the total concentration itself solves the heat equation, and global existence for bounded nonnegative initial data follows directly, without this growth restriction.
\end{remark}

\section{Conclusion and perspectives}\label{sec:conclusion}
We have investigated the construction of local Lyapunov densities for a balanced reaction--diffusion system on the invariant strip $\RM$, with distinct diffusion coefficients. The central point is that the classical Barabanova constant $\KB=4ab/(a-b)^2$ governs not only an explicit exponential construction but also the optimal exponential coercivity of the entire compatible density class.

More precisely, the pointwise characterization in Theorem~\ref{thm:characterization} provides the exact relation between the reaction direction and the diffusion quadratic form. For positive multiplicatively separable densities the prescribed-factor criterion and the least normalized weight identify the precise obstruction to construction. For general compatible densities the sets of attainable exponential rates are
\[
 \mathcal E_{\rm gen}=(0,\bc],\qquad
 \mathcal E_{\rm sep}=\mathcal E_{\rm comp}=(0,\bc),
 \qquad \bc=\frac{\KB}{M},
\]
where $\mathcal E_{\rm comp}$ refers to densities with a matching uniform exponential upper bound. In particular, the critical rate can be attained, but not by a positive product density or by a density bounded above at $u=M$ by a constant multiple of $e^{\bc v}$.

The principal endpoint conclusion is the following equivalence. For a positive, eventually nondecreasing doubling envelope $G$, there exists a compatible density with $H(u,v)\geq c_0e^{\bc v}$ on $\RM$ and $H(M,v)\leq C G(v)e^{\bc v}$ on a tail if and only if
\[
 \boxed{\displaystyle\int^\infty G(v)^{-1/\KB}\,\dd v<\infty.}
\]
Thus the obstruction and the construction are governed by one and the same integral. In particular a polynomial correction $(1+v)^k$ is admissible exactly for $k>\KB$; at the polynomial threshold the same strict inequality appears for the logarithmic exponent, and this hierarchy extends to any finite sequence of iterated logarithms. For smooth envelopes with controlled logarithmic derivatives the construction gives precise endpoint asymptotics, whereas general nondecreasing doubling envelopes yield two-sided comparability. The transition region $z=(1-x)E(q)=O(1)$ in the constructed dual profile has width of order $M/E(q)$ at fixed dual $q$. This is not a universal pointwise layer-width assertion at fixed physical $v$, and the strict envelope thresholds are not universal pointwise lower bounds. Arbitrary nonmonotone envelopes are not covered by the integral criterion. Failure of doubling is not itself an obstruction: sufficiently large envelopes, for example those dominating a suitable quadratic correction in the dual variable, are admissible by comparison.

For the PDE, the resulting sufficient global-existence and uniform boundedness condition under $f(u,v)\leq C_f e^{\alpha v}$ is
\[
 \alpha M\leq \KB\quad(N=1),\qquad
 \alpha M<\frac{2\KB}{N}\quad(N\geq2).
\]
In dimension one the equality case follows from attainment of the critical coercivity rate. In higher dimensions the strict inequality enters the smoothing argument through the requirement $p>N/2$. These are sufficient conditions for this continuation argument, not necessary conditions for global existence. No finite-time blow-up conclusion follows when they fail, nor does the density obstruction alone decide global solvability for superexponential reactions.

\paragraph{Perspectives.}
The characterization and the sharp threshold suggest several further problems: analogous optimal coercivity questions for non-diagonal diffusion and systems with more than two components; the construction of gradient-dependent or time-dependent functionals beyond the present local class; and the possible improvement of PDE continuation estimates at critical exponents, in particular when $N\geq2$. The behavior of balanced systems with superexponential nonlinearities must be investigated separately, using additional estimates or techniques beyond a local monotone density with exponential coercivity.
The distinction between ordinary convexity and diffusion compatibility also explains why simply choosing a convex function of the total concentration is not sufficient when $a\ne b$. For the extremal curvature exponent $\KB$, the determinant of the diffusion matrix for the explicit Barabanova weight vanishes, for every admissible choice of $C$. More precisely, for $H=g_C(u)e^{\beta v}$ with the exponent $\KB$, one has
\begin{equation}\label{eq:rank-one}
 \mathcal D_H(t)=b\int_\Omega H(u,v)\left|\beta\nabla v+
 \frac{(a+b)\KB}{2b(C-u)}\nabla u\right|^2 dx.
\end{equation}
Indeed the equality $4abH_{uu}H_{vv}=(a+b)^2H_{uv}^2$ together with $H_{vv}=\beta^2H$ and $H_{uv}=\beta\KB H/(C-u)$ allows the diffusion quadratic form to be written as this square. Equivalently, setting
\[
 W(u,v)=\beta v-\frac{(a+b)\KB}{2b}\log(C-u),
\]
we have $\mathcal D_H=b\int_\Omega H\abs{\nabla W}^2dx$. This identity identifies a natural gradient-dependent functional for further study. No monotonicity of the gradient-dependent functional itself has been established here.

\end{document}